\documentclass[a4paper,fleqn]{amsart}
\pdfoutput=1

\usepackage[T1]{fontenc}
\usepackage[utf8]{inputenc}
\usepackage[english]{babel}
\usepackage{lmodern}
\usepackage[nopatch=footnote]{microtype}
\usepackage[hmargin=3cm,vmargin=3.5cm]{geometry}
\usepackage{amsmath,amssymb,amsthm,mathtools}
\usepackage{graphicx}
\usepackage{booktabs}
\usepackage{caption}
\usepackage{makecell}
\usepackage{multirow}
\usepackage{enumitem}
\usepackage{csquotes}
\usepackage{hyperref}
\hypersetup{hidelinks}

\usepackage{svg}

\usepackage[
  backend=biber,
  style=alphabetic,
  sorting=nyt,
  giveninits=true,
  maxbibnames=99
]{biblatex}
\AtEveryBibitem{\clearfield{url}\clearfield{urlyear}\clearfield{urlmonth}\clearfield{urlday}}

\newtheorem{theorem}{Theorem}[section]
\newtheorem{proposition}[theorem]{Proposition}
\newtheorem{lemma}[theorem]{Lemma}
\newtheorem{corollary}[theorem]{Corollary}
\theoremstyle{definition}
\newtheorem{definition}[theorem]{Definition}

\theoremstyle{remark}

\newcommand{\V}{\mathcal V}

\newcommand{\C}{\mathbb C}
\newcommand{\Q}{\mathbb Q}

\newcommand{\gr}{\operatorname{Gr}}
\newcommand{\Ann}{\operatorname{Ann}}
\newcommand{\AESZ}{\operatorname{AESZ}}
\newcommand{\dd}{\mathrm d}

\usepackage{xcolor, soul}
\definecolor{bubbles}{rgb}{0.91, 1.0, 1.0}
\definecolor{aquamarine}{rgb}{0.5, 1.0, 0.83}
\definecolor{bubblegum}{rgb}{0.99, 0.76, 0.8}
\definecolor{bluebell}{rgb}{0.64, 0.64, 0.82}
\definecolor{dollarbill}{rgb}{0.72, 0.93, 0.6}

\usepackage[leftbars, color]{changebar}
\usepackage[dvipsnames]{xcolor}
\cbcolor{Salmon}
\title[Hodge points from two-parameter Calabi--Yau motives]
{Hodge points from two-parameter Calabi--Yau motives}

\author{Ilia Gaiur}
\address{Institut des Hautes Études Scientifiques, 35 route de Chartres, 91440 Bures-sur-Yvette, France}
\email{gaiur@ihes.fr}

\author{Vasily Golyshev}
\address{
Laboratoire de Mathématiques de Versailles, LMV - UMR 8100 Bâtiment Fermat, Université de Versailles, Saint-Quentin-en-Yvelines, 45 avenue des États-Unis 78035 VERSAILLES CEDEX\\
and 
PRIMI (Polo di Ricerca Interuniversitario in Matematica e Informatica) and IGAP (Institute for Geometry and Physics), c/o Math Section of the ICTP, Strada Costiera~11, Trieste~34151, Italy
}
\email{vasily.v.golyshev@gmail.com}
\thanks{VG gratefully acknowledges the support of the Jean d’Alembert Program 2026–2028, which made his stay at the Laboratoire de Mathématiques de Versailles possible; the support of the Baden--W\"urttemberg Foundation; the support of an anonymous donor. }

\author{Matt Kerr}
\address{Department of Mathematics, Campus Box 1146 Washington University in St. Louis, St. Louis, MO 63130, USA}
\email{matkerr@wustl.edu}
\thanks{MK thanks Colleen Robles for discussions on Zilber--Pink and acknowledges support from NSF Grant DMS-2502708 and the Simons Foundation.}

\author[E. Pichon-Pharabod]{Eric Pichon-Pharabod}
\address{Mathematical Institute, University of Oxford, Andrew Wiles Building, Radcliffe Observatory Quarter (550), Woodstock Road, Oxford, OX2 6GG, United Kingdom.}
\email{ eric.pichon-pharabod@maths.ox.ac.uk}
\thanks{EPP is funded by the European Union (ERC Synergy Grant MaScAmp 101167287). Views and opinions expressed are however those of the author(s) only and do not necessarily reflect those of the European Union or the European Research Council. Neither the European Union nor the granting authority can be held responsible for them.}

\date{}

\begin{document}

\begin{abstract}
We prove the splittings of variation of Hodge structure associated to Calabi--Yau operators at certain fibres.
The basic mechanism is the intersection of two Hodge divisors: along each divisor a rank-two factor splits from a variation of type $(1,2,2,1)$, and transversality together with infinitesimal Torelli forces the two splittings to be distinct at the intersection. We formulate this criterion and apply it to several Calabi--Yau operators. 
With this method, we are able to prove that thirteen points of Calabi--Yau operators are Hodge points.
Furthermore, we encounter two \emph{orphan} Calabi--Yau operators which we prove have a Hodge point as well.
We finally discuss an example for which numerical evidence indicates the expected splitting but we were unsuccessful in applying our approach.
\end{abstract}

\maketitle

\section{Introduction}

Special points at which a Calabi--Yau Hodge structure acquires extra rational sub-Hodge structures are instances of the general theory of Hodge loci; algebraicity of such loci and their arithmetic refinements are classical themes in the work of Cattani--Deligne--Kaplan and, more recently, Bakker--Klingler--Tsimerman, while the differential-geometric and Mumford--Tate-theoretic structure of variations of Hodge structure is discussed by Griffiths, Carlson--Green--Griffiths--Harris, and Green--Griffiths--Kerr \parencite{CattaniDeligneKaplan_1995,BakkerKlinglerTsimerman_2020,Griffiths_1970,CarlsonGreenGriffithsHarris_1983,GreenGriffithsKerr_2012}. 
In the Calabi--Yau setting, rank-two attractor phenomena have been studied in particular by Moore, Candelas--de la Ossa--Elmi--van Straten, Yang, and Bönisch--Klemm--Scheidegger--Zagier \parencite{Moore_1998,CandelasEtAl_2020,Yang_2021,BonischEtAl_2024}. 
Hodge points are also of arithmetic interest in connection with Ramanujan-type formulae for $1/\pi^2$, as the rational splitting at such points induces additional Hodge classes in the rank-five exterior-square variation, giving rise to special relations among its periods.

In concrete one-parameter families, numerical or $p$-adic methods often provide convincing candidates. 
Certifying that a candidate is genuinely a Hodge point is substantially more difficult.
This was achieved recently for the hypergeometric operator $\AESZ\#4$ by \textcite{ChenScheidegger_2026}, and even more recently \textcite{XiaoWu_2026} proved the splitting for a candidate of $\AESZ\#34$ studied by \textcite{Dummigan_2026}.
The purpose of this paper is to describe and implement a two-parameter strategy for such certifications, using operators from the AESZ list \parencite{AlmkvistEtAl_2005} as our main examples.
This method allows us to certify a handful of examples, which we summarise in the following theorem.

\begin{theorem}\label{thm:hodge_points}
The points listed in Table~\ref{tab:certified_hodge_points} are Hodge points of the corresponding operators.
\end{theorem}

\begin{table}[ht]
\footnotesize
\centering
\begin{tabular}{ccccc}
\toprule
New number & Operator & Hodge point\\
\midrule
4.5.1 & 17  & $-1$ \\
4.5.71 & 290 & $1/729$\\
4.5.5 & 22  & $-1$  \\
4.5.16 & 118 & $-1/32$\\
4.3.1 & 34  & $-1/7$  \\
4.3.1 & 34  & $33\pm8\sqrt{17}$  \\
4.2.13 & 36  & $-1/64$\\
4.4.33 & 55  & $1/16$ \\
\bottomrule
\end{tabular}
\quad 
\begin{tabular}{ccccc}
\toprule
New number & Operator  & Hodge point\\
\midrule
4.4.56& 277 & $-1/16384$\\
equiv. to 4.3.8& 100   & $1/8$ \\
equiv. to 4.3.9 & 101 & $1$ \\
-- &238 & $1/16$ \\
-- &107 & $-1/32$ \\
-- & $\mathcal O$ & $-1/7$ \\
-- & $\mathcal O'$ & $1/64$ \\
\\
\bottomrule
\end{tabular}
\caption{Certified Hodge points of Calabi--Yau operators. $\mathcal O$ and $\mathcal O'$ are orphan operators introduced in Sections~\ref{sec:aesz34} and \ref{sec:remaining-certified}.}
\label{tab:certified_hodge_points}
\end{table}

 The arithmetic and geometric properties of fourth-order Calabi--Yau operators, their integral variations, and their monodromy have been developed in a broad literature, including work of Doran--Morgan, van Enckevort--van Straten, Bogner, van Straten, and Almkvist--van Straten \parencite{DoranMorgan_2006,VanEnckevortVanStraten_2006,Bogner_2013,VanStraten_2018,AlmkvistVanStraten_2023}. 
 Starting from a one-parameter Calabi--Yau operator whose holomorphic solution is given by a multiple binomial sum, we introduce an auxiliary parameter into the summand. 
 This produces a two-parameter period and, through its annihilating $D$-ideal, a rank-six variation with Hodge numbers $(1,2,2,1)$. 
 The list of the two-parameter families considered in this paper is given in Table~\ref{tab:2param-extensions}.
For each such family, we search for curves along which the associated differential system becomes reducible. 
In the examples below, these curves occur when singularities of one-dimensional restrictions coalesce, and they correspond to loci on which a rank-two subvariation of type $(0,1,1,0)$ splits off.

For the family stemming from a fixed one-parameter operator $L$, one of these divisors is distinguished: its rank-four summand is the variation defined by $L$. If a second Hodge divisor meets it, then the second divisor carries another rank-four summand of type $(1,1,1,1)$. 
The key Hodge-theoretic observation is simple. 
If the two Hodge divisors meet transversally and infinitesimal Torelli holds at the intersection, then their rank-four summands cannot agree there. Their intersection therefore contains the $(3,0)$-line and gives a rational sub-Hodge structure of type $(1,0,0,1)$. Equivalently, the fibre splits as
\begin{equation}
(1,2,2,1)=(1,0,0,1)\oplus(0,1,1,0)\oplus(0,1,1,0).
\end{equation}
We state this criterion in Section~\ref{sec:criterion}.

Our main worked example is AESZ\#36. We construct the two-parameter period, determine its singular divisor, identify two Hodge divisors meeting at $(t,u)=(-1/64,1)$, and explain three ways to certify the resulting Hodge point: by checking infinitesimal Torelli numerically, by computing the global monodromy representation, and by a local monodromy analysis. We then treat $\AESZ\#34$, which has a nonlinear Hodge divisor, and $\AESZ\#238$, for which the original AESZ divisor is part of the singular locus.
Finally, we discuss $\AESZ\#111$ as an unresolved candidate.

In the appendix we certify an additional set of Hodge points following a strategy of \cite{Elmi_2020}.
When a one-parameter variation of Hodge structure of type $(1,1,1,1)$ is equipped with an involution, the smooth fixed points of the involution are likely to be Hodge points.
We apply this to the case of Hadamard products for which the underlying elliptic surface factors have compatible isogeny involutions.
This yields the following theorem.
\begin{theorem}\label{thm:hodge_points_involutions}
The points listed in Table~\ref{tab:hodge_points_involutions} are Hodge points of the corresponding operators.
\end{theorem}

\begin{table}[ht]
\footnotesize
\centering
\begin{tabular}{ccccc}
\toprule
New number & Operator & Hodge point & \thead{Hadamard\\ product}\\
\midrule
equiv. to $4.3.8$ & 100 & $1/8$        & $a*a$\\
equiv. to $4.3.9$ & 101 & $1$        & $b*b$\\
equiv. to $4.3.10$ & 103 & $-1/9$   & $c*c$ \\
-- & 107 & $-1/32$      & $d*d$\\
-- & 115 & $-1/256$     & $e*e$ \\
-- & 165 & $-1/27$      & $f*f$  \\
-- & 144 & $-1/72$      & $g*g$ \\
-- & 145 & $-1/729$     & $h*h$  \\
-- & 155 & $-1/4096$    &   $i*i$ \\
-- & 166 & $-1/186624$  &  $j*j$\\
$4.8.8$ & 161  & $\pm\sqrt{-3}/9$      & $b*f$\\
$4.8.3$ & 105  & $\pm\sqrt{-1}/16$      & $a*d$\\
\bottomrule
\end{tabular}
\caption{Hodge points of Calabi--Yau operators coming from involutions.}
\label{tab:hodge_points_involutions}
\end{table}

\section{Two-parameter extensions and Hodge divisors}
\label{sec:setup}

This section collects the Hodge-theoretic mechanism used throughout the paper. 
The construction has three steps. 
First, the fourth-order Calabi--Yau operator is enlarged to a rank-six two-parameter differential system. 
Second, on certain divisors the corresponding order-six Picard--Fuchs equation splits as the symmetric sum of irreducible operators of orders four and two; Proposition~\ref{prop:dmodule-splitting} explains how this produces a splitting of variations of Hodge structure. 
Finally, two such divisors are intersected. 
Transversality, together with infinitesimal Torelli, forces the two rank-four summands to be distinct, and Proposition~\ref{prop:criterion} then produces the desired rank-two Hodge substructure.

\subsection{From binomial sums to two-parameter rational variations of Hodge structure}

For many Calabi--Yau operators no geometric model is known a priori. 
However, when the holomorphic solution at a maximal unipotent monodromy point is a multiple binomial sum in the sense of \textcite{BostanEtAl_2017}, the methods of this paper can represent its generating function as a residue, or equivalently as a period of a rational function. 
This often gives a toric hypersurface realisation of the corresponding period.

The same construction is compatible with the introduction of auxiliary parameters. 
If a summation index $k$ appears in the binomial expression, multiplying the summand by $u^k$ embeds the original one-parameter period into a two-parameter function $f(t,u)$ and defines a two-parameter variation of Hodge structure $\mathcal V$. 
We use similar elementary enlargements throughout the paper.

Let $D=\Q(t,u)\langle\partial_t,\partial_u\rangle$ be the corresponding ring of differential operators over $\Q(t,u)$ and set
\begin{equation}
\Ann_f=\{L\in D\mid L(f)=0\},\qquad M=D/\Ann_f.
\end{equation}
In particular the class of $1$ in $M$ corresponds to the holomorphic form $f(t,u)$.
The examples considered here have holonomic rank six. We compute defining operators and Gr\"obner bases for $\Ann_f$ by creative telescoping \parencite{Zeilberger_1991,Chyzak_2014,Koutschan_2010}. 
In geometric realisations, the resulting differential module is the de Rham realisation of $\mathcal V$.

For a curve obtained by fixing one parameter, reducibility may be detected at the differential-equation level. 
For instance, if $1,\partial_t,\ldots,\partial_t^5$ is a generic basis of $M$, then expressing $\partial_t^6$ in this basis gives a scalar Picard--Fuchs operator in $t$ of order six. 
On a special divisor, a degeneration of this cyclic basis can force the order-six operator to factor into operators of orders four and two. 
In the geometric situations below, this factorisation detects the corresponding decomposition of $\mathcal V$ into rank-four and rank-two subvariations.

We can additionally use the geometric model to justify that the variation of Hodge structure is defined over $\Q$, that is, that its monodromy representation can be given by matrices with rational entries.
We do so by embedding the variation of the period in the variation of the parabolic cohomology of the toric threefold hypersurface $X_{t,u}\subset {\C^*}^4$, as follows.
In the examples below, the equation of $X_{t,u}$ is usually cubic in two of the toric coordinates. 
Projecting onto the other two coordinates, we obtain an elliptic fibration of the threefold.
Integrating one of these coordinates, we obtain a fibration by elliptic K3 surfaces $\pi_{t,u}\colon X_{t,u}\to \C^*$.
Let $U_{t,u}$ be the complement of the critical values of $\pi_{t,u}$ in $\C^*$ and $j\colon U_{t,u}\hookrightarrow \C^*$ be the inclusion.
Over $U_{t,u}$, $\pi_{t,u}$ defines a smooth family of elliptic K3 surfaces giving rise to the local system $\mathcal U := R_2\pi_*\mathbb Z\mid_{U_{t,u}}$.
The \emph{parabolic homology} $H_3^{\mathrm p}(X_{t,u})$ of $\pi_{t,u}\colon X_{t,u}\to \C^*$ is the image of the map
\begin{equation}
     H_1(\C^*, j_*\mathcal U)\hookrightarrow H_3(X_{t,u})\,.
\end{equation}
It is the lattice of three-cycles of the threefold that can be obtained by transporting a two-cycle of the K3 fibre along a loop in $\C^*$.
In particular, the deformation of the parameters $t$ and $u$ away from a discriminant locus where critical values of $\pi_{t,u}$ coalesce induces an isomonodromic deformation of $\mathcal U$ and $H_3^{\mathrm p}(X_{t,u})$ defines an integral local system over $S$.

If the integral of the integrand of $f(t,u)$ on a cycle of $H_3^{\mathrm p}(X_{t,u})$ is nonzero, then $\mathcal V$ intersects the rational variation of $H_3^{\mathrm p}(X_{t,u})$.
In particular if $\mathcal V$ is irreducible, it is a subvariation of $H_3^{\mathrm p}(X_{t,u})$.
The following lemma shows that if additionally $\operatorname{rk}H_3^{\mathrm p}(X_{t,u}) < 12$, then $\mathcal V$ is also defined over $\Q$.
\begin{lemma}\label{lem:subvariation_rationality}
Let $\mathcal V$ be a rational variation of Hodge structure, and let $\mathcal W$ be an irreducible complex subvariation.
If $\operatorname{rk}\mathcal V<2\operatorname{rk}\mathcal W$, then $\mathcal W$ is a rational variation of Hodge structure.
\end{lemma}
\begin{proof}
Assume the opposite and consider a Galois conjugate $\overline{\mathcal W}\ne \mathcal W$ of $\mathcal W$.
Then $\operatorname{rk}\mathcal W + \operatorname{rk}\overline{\mathcal W} > \operatorname{rk}\mathcal V$, so that $\mathcal W\cap \overline{\mathcal W}$ is a proper nontrivial subvariation of $\mathcal W$.
This contradicts the assumed irreducibility of $\mathcal W$.
\end{proof}

We now establish the rational structure of the two-parameter differential systems we are considering using this approach. 
For each family in Table~\ref{tab:2param-extensions}, projection onto the coordinate $w$ yields a family of elliptic K3 surfaces. 
We compute the integral homology of a smooth K3 fibre and its monodromy representation as $w$ varies using the methods of \cite{Pichon-Pharabod_2025, Pichon-PharabodTelen_2025}. 
Following Dettweiler–Wewers \cite{DettweilerWewers_2006, DettweilerWewers_2006a}, this determines the parabolic homology $H_1(\mathbb P^1,j_*\mathcal U)$, where $\mathcal U$ is the relevant rational local system of second cohomology of the K3 fibres.

The corresponding parabolic homology classes are represented by three-cycles obtained by transporting transcendental two-cycles of the K3 fibres along paths in the $w$-plane. 
Integrating the residue forms associated with the rational functions in Table~\ref{tab:2param-extensions} over these three-cycles realises the periods under consideration within the parabolic cohomology variation. 
In particular, the rank-six variation $\mathcal V$ generated by these periods is a complex subvariation of the rational parabolic cohomology variation.
Furthermore, computing the monodromy representation of $\mathcal V$ shows that it is irreducible.

The parabolic ranks of a generic threefold in the family are given in Table 6. Since these ranks are strictly less than twelve and the rank-six differential systems are irreducible, Lemma~\ref{lem:subvariation_rationality} implies that the corresponding variations are defined over $\Q$.

\subsection{From a differential splitting to a Hodge splitting}

We provide a lemma that allows us to detect special divisors along which the variation of Hodge structure splits from a differential algebra computation.
\begin{definition}
Let $\V$ be a variation of Hodge structure of type $(1,2,2,1)$ over a smooth surface $S$. A \emph{Hodge divisor} is a curve $C\subset S$ such that
\begin{equation}
\V|_C\cong \V'\oplus\V'',
\end{equation}
where $\V'$ has Hodge numbers $(1,1,1,1)$ and $\V''$ has Hodge numbers $(0,1,1,0)$.

A point $p\in S$ is a \emph{Hodge point} if the fibre splits over $\Q$ as
\begin{equation}
\V_p\cong U\oplus W_1\oplus W_2,
\end{equation}
with Hodge types $(1,0,0,1)$, $(0,1,1,0)$ and $(0,1,1,0)$, respectively.
\end{definition}

The following proposition is the bridge between the differential-equation computations and the Hodge-theoretic language used below.

\begin{proposition}\label{prop:dmodule-splitting}
Let $\mathcal L$ be a Picard--Fuchs equation associated to a polarised rational variation of Hodge structure $\mathcal V$ of rank $6$, weight $3$ and level $3$ over $\mathbb Q$.
If $\mathcal L$ is the symmetric sum $\mathcal L_4\boxplus \mathcal L_2$ of two irreducible operators of orders $4$ and $2$ respectively, i.e., the minimal operator annihilating solutions of both $\mathcal L_4$ and $\mathcal L_2$, then 
\begin{itemize}
\item $\mathcal V$ has type $(1,2,2,1)$; and
\item there is a corresponding rational splitting of polarised variations of Hodge structure $\mathcal V = {\mathcal W}_4\oplus {\mathcal W}_2$ where $\mathcal W_4$ has type $(1,1,1,1)$ and $\mathcal W_2$ has type $(0,1,1,0)$.
\end{itemize}
\end{proposition}
\begin{proof}
The solution sheaves of $\mathcal L_2$ and $\mathcal L_4$ give a decomposition of the underlying local system into two irreducible subsystems of rank $2$ and $4$.
\textcite[Proposition 1.13]{Deligne_1987} shows that these subsystems correspond to subvariations of Hodge structure, inducing a complex splitting $\mathcal V=\mathcal W_4\oplus \mathcal W_2$.
Lemma~\ref{lem:subvariation_rationality} shows that $\mathcal W_4$ is defined over $\Q$, and by semi-simplicity so is $\mathcal W_2$.
The Hodge numbers of $\mathcal W_2$ can be either $(0,1,1,0)$ or $(1,0,0,1)$.
However in the latter case, we have that $F^3\mathcal W_2=F^2\mathcal W_2$, and Griffiths transversality therefore implies that the corresponding variation is flat, which in turn contradicts the fact that $\mathcal L_2$ is irreducible. 
Therefore $\mathcal W_2$ has type $(0,1,1,0)$, and $\mathcal W_4$ has type $(1,1,1,1)$ or $(0,2,2,0)$. 
Because the level is $3$, the last possibility is excluded.
\end{proof}

To check whether a given divisor $D\subset S$ is a Hodge divisor, it is therefore sufficient to compute the restriction of the D-module to the divisor and check whether the resulting scalar operator has a right factor.
The purpose of the next two subsections is to give a practical criterion for producing Hodge points from intersections of Hodge divisors.

\subsection{Infinitesimal Torelli}\label{sec:infinitesimal_torelli}

\begin{definition}
We say that infinitesimal Torelli holds at $p\in S$ if the differential of the period map is injective at $p$. 
Equivalently, for a local generator $\omega$ of the third step of the Hodge filtration $F^3\V$, the map
\begin{equation}
T_pS\longrightarrow \gr_F^2\V_p := F^2\V_p/F^3\V_p,\qquad
v\longmapsto \overline\nabla_v\omega_p
\end{equation}
is injective.
\end{definition}

In local coordinates $(t,u)$ this amounts to the linear independence, modulo $F^3$, of $\nabla_{\partial_t}\omega$ and $\nabla_{\partial_u}\omega$. 
This is the usual infinitesimal variation-of-Hodge-structure formulation of the period-map differential \parencite{Griffiths_1970,CarlsonGreenGriffithsHarris_1983}.

For the type $(1,2,2,1)$ variations considered here, $\dim F^3=1$ and $\dim F^2=3$. 
The cyclic vector $1$ represents a local generator of $F^3$, while Griffiths transversality places $\partial_t$ and $\partial_u$ in $F^2$. 
Consequently, in our $D$-module computations it is enough to check that $1,\partial_t,\partial_u$ remain independent after specialisation: they then form a basis of $F^2$, and the classes of $\partial_t$ and $\partial_u$ form a basis of $\gr_F^2$. 
A Gr\"obner basis provides a practical test for this independence: if the leading coefficients of the Gröbner basis remain nonzero at the specialisation point, the initial monomials do not change and the chosen standard monomials remain a basis.

\subsection{A transversal-intersection criterion}
\label{sec:criterion}

We can now state the Hodge-theoretic mechanism used in the examples. 
The role of infinitesimal Torelli is to ensure that two transverse Hodge divisors give genuinely different rank-four sub-Hodge structures at their intersection.

\begin{proposition}\label{prop:criterion}
Let $\V$ be a variation of $\Q$-Hodge structure of type $(1,2,2,1)$ over a smooth surface $S$. 
Suppose that $C,\widetilde C\subset S$ are Hodge divisors with
\begin{equation}
\V|_C\cong \V'\oplus\V'',\qquad
\V|_{\widetilde C}\cong \widetilde\V'\oplus\widetilde\V'',
\end{equation}
where the primed summands have type $(1,1,1,1)$ and the double-primed summands have type $(0,1,1,0)$. 
If $p\in C\cap\widetilde C$ is a transverse intersection and infinitesimal Torelli holds for $\V$ at $p$, then $p$ is a Hodge point.
\end{proposition}

\begin{proof}
Let $\omega$ be a nowhere-vanishing local section of $F^3\V$. Choose local coordinates $(x,y)$ at $p$ such that $C$ is given by $y=0$ and $\widetilde C$ by $x=0$. Infinitesimal Torelli implies that
\begin{equation}
\eta_x:=\overline\nabla_{\partial_x}\omega|_p
\quad\text{and} \quad
\eta_y:=\overline\nabla_{\partial_y}\omega|_p
\end{equation}
span $\gr_F^2\V_p$. Since $\V'$ and $\widetilde\V'$ contain the restrictions of $\omega$ along $C$ and $\widetilde C$, respectively, $\gr_F^2\V'_p$ contains $\eta_x$ and $\gr_F^2\widetilde\V'_p$ contains $\eta_y$.

If $\V'_p=\widetilde\V'_p$ as subspaces of $\V_p$, then their one-dimensional $\gr_F^2$ pieces would agree, forcing $\eta_x$ and $\eta_y$ to be dependent. Hence
\begin{equation}
U:=\V'_p\cap\widetilde\V'_p
\end{equation}
is a proper rational sub-Hodge structure of each rank-four summand. 
As $U$ is a rational sub-Hodge structure, it has even rank, and therefore has to have rank $2$.
Furthermore, since $U$ contains the line $F^3\V_p$, it has type $(1,0,0,1)$. Thus $\V'_p$ splits as a direct sum of types $(1,0,0,1)$ and $(0,1,1,0)$; together with $\V''_p$, this gives the required decomposition of $\V_p$.
\end{proof}

The explicit calculations below therefore follow the same pattern: construct the rank-six two-parameter system, identify two divisors on which it splits into irreducible rank-four and rank-two pieces, verify transversality at their intersection, and check infinitesimal Torelli there by the $D$-module criterion above. Proposition~\ref{prop:criterion} then identifies the intersection as a Hodge point.

\subsection{Discriminant and monodromy}\label{sec:discriminant_monodromy}

The discriminant, or singular locus, $\Sigma = \operatorname{Sing}(M)\subset S$ of the $D$-module $M$ is the set of points in the base above which the Gauss--Manin connection is singular.
Given a loop $\ell\in \pi_1(S\setminus \Sigma, p)$, analytic continuation along $\ell$ induces a linear action on $\mathcal V_p$ called the action of monodromy along $\ell$.
The monodromy group is the image of the induced representation $\pi_1(S\setminus \Sigma, p)\to GL(\mathcal V_p)$.

Given a divisor $D\subset S$ containing $p$, there is a natural map $\pi_1(D\setminus \Sigma, p)\to \pi_1(S\setminus \Sigma, p)$.
In the case where $D$ has transverse intersection with (the projectivisation of) $\Sigma$, this map is surjective, and therefore the induced monodromy representation captures the entire monodromy group.
In particular, if the global variation of Hodge structure $\mathcal V$ is irreducible, its restriction to $D$ has to be as well.
Indeed, the variation of Hodge structure splits if and only if the monodromy representation is reducible, which cannot happen if the monodromy group is not smaller.

Similarly, consider a one-parameter family $\{D_t\}_{t\in \mathbb P^1}$ of algebraic divisors and denote by $\Sigma_t = \Sigma\cap D_t$. 
For generic values of the parameter, the cardinality of $\Sigma_t$ will be equal to $m = \max_t\#\Sigma_t$.
All divisors $D_t$ have the same intersection profile with $\Sigma$ for $t$ in the open $U=\{t \in \mathbb P^1\mid \#\Sigma_t= m\}$, and the restricted family $\{D_t\}_{t\in U}$ induces an isomonodromic deformation of the underlying local system.
In particular, the image of $\pi_1(D_t\setminus\Sigma)\to \pi_1(S\setminus\Sigma)$ does not depend on $t\in U$, and therefore neither does the monodromy group.
Therefore, irreducibility of the variation on one member of the family implies irreducibility for any $t\in U$.
Conversely, deforming $t$ to $t_0\in \mathbb P^1\setminus U$, we obtain a map $\pi_1(D_{t_0}\setminus\Sigma)\to \pi_1(D_t\setminus\Sigma)$ factoring through the monodromy representation on $D_{t_0}$, so irreducibility of the variation on $D_{t_0}$ implies irreducibility on $D_t$ for $t\in U$.
In particular, it allows us to reduce the search for Hodge divisors of a given degree to a finite problem, by imposing a maximal set of constraints such as tangency to $\Sigma$ or intersection with the singular locus of $\Sigma$, so that divisors satisfying them are rigid.

\section{An introductory example: AESZ\#36}
\label{sec:aesz36}

\subsection{The two-parameter period and geometric model}

Consider
\begin{equation}\label{eq:aesz36-period}
f(t,u)=\sum_{n=0}^{\infty}\sum_{k=0}^{n}
\binom{2n}{n}^{2}\binom{n}{k}\binom{2k}{k}
\binom{2n-2k}{n-k}t^n u^k.
\end{equation}
At $u=1$ this specialises to the holomorphic period of AESZ\#36. 
The algorithm of \textcite{BostanEtAl_2017} gives a description of \eqref{eq:aesz36-period} as a residue period of the toric hypersurface family given by the equation
\begin{equation}\label{eq:aesz36-hypersurface}
P := x_1x_2x_3x_4 - \bigl(x_4(1+x_3)^2u+x_3(1+x_4)^2\bigr)
(1+x_2)^2(1+x_1)^2t=0.
\end{equation}
More precisely, we have
\begin{equation}\label{eq:aesz36-residue}
f(t,u)=\frac{1}{(2\pi i)^4}\oint
\frac{\dd x_1\,\dd x_2\,\dd x_3\,\dd x_4}{P}\,,
\end{equation}
where the integration contour is a small four-torus around the origin. The associated Newton polytope has a single interior lattice point, consistent with the Calabi--Yau nature of the hypersurface model. 

As $P$ is cubic in $x_3$ and $x_4$, projecting onto the $(x_1,x_2)$ plane yields a fibration by elliptic curves, and integrating $x_2$ gives a fibration by elliptic K3 surfaces.
The period computations and Picard--Fuchs systems can be obtained from the rational function representation using creative telescoping. 
For numerical period and homology computations we use the methods of \textcite{LairezEtAl_2024}; related monodromy calculations for Calabi--Yau type operators are discussed by van Enckevort--van Straten \parencite{VanEnckevortVanStraten_2006}.

\subsection{The discriminant and coalescence}

For \eqref{eq:aesz36-period}, the discriminant is given up to multiplicity by
\begin{equation}\label{eq:aesz36-discriminant}
\Delta(t,u)=tu(u+1)(64t-1) (64tu-1)(64t + 64tu-1).
\end{equation}
Under the change of variables $t, v=ut$
it becomes the line arrangement
\begin{equation}\label{eq:aesz36-normalised-discriminant}
\widetilde\Delta(t,v)= t v (v+t) (64t-1) (64v-1) (64t + 64v-1) .
\end{equation}
Writing $L_{(a,b,c)}$ for the line $64at+64bv+c=0$, and $L_\infty$ for the line at infinity, the components of the discriminant are
\begin{equation}
L_{(1,0,0)},\quad\ L_{(0,1,0)},\quad\ L_{(1,1,0)},\quad\
 L_{(1,0,-1)},\quad\ L_{(0,1,-1)},\quad\ L_{(1,1,-1)},\quad\text{and }\ L_\infty.
\end{equation}

\begin{figure}[ht]
\centering
\includegraphics[width=.58\linewidth]{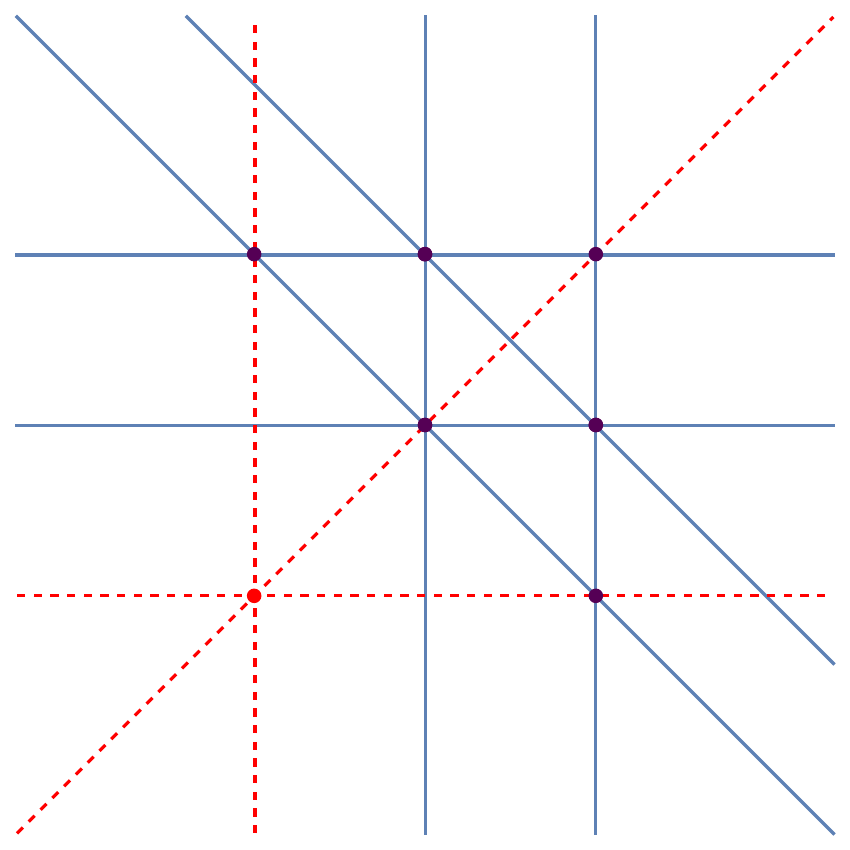}
\caption{The discriminant of the two-parameter extension of AESZ\#36 (blue) in the coordinates $t$ and $v$, together with Hodge lines (dashed red).}
\label{fig:aesz36-lines}
\end{figure}

We now illustrate the discussion of Section~\ref{sec:discriminant_monodromy} with the example of $L_{(1,0,1)}$. 
The minimal number of set-theoretic intersection points (including infinity) of a line with the discriminant is four, attained by the three lines $L_{(1,0,1)}$, $L_{(0,1,1)}$ and $L_{(1,-1,0)}$, represented in red in Fig. \ref{fig:aesz36-lines}.
The third line is the Hodge divisor carrying the original $\AESZ_{\#36}$ variation, by construction.
The next section shows that the other two are also Hodge divisors.

For a generic fixed value $t=t_0$, the restriction of the D-module to the divisor $L_{(1,0,-64t_0)}$ parametrised by the coordinate $v$ has five singular values $v\in \{0,1/64, -t_0, 1/64-t_0,\infty\}$ and is irreducible of rank six. 
Varying $t_0$ gives an isomonodromic deformation away from collisions. 
At the specialisation $t_0=-1/64$, the fundamental group of the punctured fibre changes because the singular values $1/64$ and $-t_0$ coalesce.
In this example, the restricted monodromy representation becomes reducible, as shown in the next section.
This is a familiar mechanism in the theory of isomonodromic confluence and higher-rank Fuchsian systems; compare, for example, Bolibrukh and the analysis of restrictions in Ebisu--Haraoka--Kaneko--Ochiai--Sasaki--Yoshida \parencite{bolibrukh2001regular,ebisu2023study}. 
This is the mechanism that produces candidate Hodge divisors in the examples below.

\subsection{The three linear Hodge divisors}

Generically, the classes $1,\partial_t,\partial_t^2,\ldots,\partial_t^5$ form a basis of $M=D/\Ann_f$ over $\C(t,u)$. 
Expressing $\partial_t^6$ in this basis yields the scalar operator of order six underlying the variation of Hodge structure along a generic vertical line $u=\text{constant}$. 
On $L_{(1,-1,0)}$ the cyclic basis degenerates: $\partial_t^4$ becomes a linear combination of lower-order classes, and the specialised order-six operator is the symmetric sum of irreducible operators of orders four and two. 
Up to a gauge transformation, the rank-four operator is $\AESZ_{\#36}$ and, up to scaling by $4$, the rank-two piece is the operator of the Legendre family; 
the elliptic-surface side of these identifications fits the classical classification of extremal rational elliptic surfaces \parencite{MirandaPersson_1986}, namely operator $A$ in \textcite[p.~1231]{AlmkvistVanStraten_2023}, with holomorphic solution
\begin{equation}
1+4t+36t^2+400t^3+4900t^4+\cdots.
\end{equation}
If $A$ is an operator with solution $\phi(s)$, we denote by $A_\lambda$ the operator with solution $\tilde \phi(s) = \phi(\lambda s)$.
Proposition~\ref{prop:dmodule-splitting} therefore gives a splitting of the restricted variation into summands of types $(1,1,1,1)$ and $(0,1,1,0)$. In particular, $L_{(1,-1,0)}$ is a Hodge divisor.

The same computation in the $u$-direction shows that on $L_{(1,0,1)}$ the order-six operator is again the symmetric sum of irreducible operators of orders four and two. 
Its rank-two component is isomorphic to the Legendre family, while the rank-four component is equivalent to $\AESZ_{\#36}$ up to multiplying the solutions by a square root. We denote the resulting operator by $\AESZ_{\#36}\boxtimes\, s^{1/2}$. 
Proposition~\ref{prop:dmodule-splitting} therefore shows that $L_{(1,0,1)}$ is a second Hodge divisor.

The third and last line intersecting the discriminant in only four points is $L_{(0,1,1)}$, and a similar decomposition happens, yielding a third Hodge divisor.
The three lines $L_{(1,-1,0)}$, $L_{(1,0,1)}$ and $L_{(0,1,1)}$ are concurrent, intersecting at the point
$p=(p_t, p_u) = \left(-1/64,1\right)$.
\begin{table}[ht]
\centering
\begin{tabular}{ccccc}
\toprule
\multirow{ 2}{*}{Hodge divisor} & \multicolumn{2}{c}{Parametrisation} & \multirow{ 2}{*}{$\mathcal L_2$} & \multirow{ 2}{*}{$\mathcal L_4$}\\
&t&u&\\
\midrule
$L_{(1,-1,0)}$
& $s$ & $1$
& $A_{4}$
& $\AESZ_{\#36}$\\
$L_{(1,0,1)}$
& $-1/64$ & $-1/(64s)$
& $A_{4}\boxtimes s^{1/2}$
& $\AESZ_{\#36}\boxtimes \,s^{1/2}$\\
$L_{(0,1,1)}$
& $1/(64^2s)$ & $-64s$
& $A_{4}\boxtimes s^{-1/2}$
& $\AESZ_{\#36}\boxtimes \,s^{1/2}$\\
\bottomrule
\end{tabular}
\caption{Linear Hodge divisors of the 2-parameter extension of $\AESZ_{\#36}$.}
\label{tab:hodge_divisors_aesz36}
\end{table}

Table~\ref{tab:hodge_divisors_aesz36} summarises the variations carried by the three Hodge divisors. 
The given parametrisations of the divisors are chosen such that the rank-four operator is directly $\AESZ_{\#36}$, without any transformation of the parameter being required.
In particular, one can see that the point $p$ is attained for all of the parametrisations at $s=-1/64$, so that $p$ corresponds to the same point of $\AESZ_{\#36}$ for all its realisations.

\subsection{Infinitesimal Torelli and the Hodge point}

For the Gr\"obner order used in the computation, a Gr\"obner basis of $\Ann_f$ has leading monomials
\begin{equation}
\partial_t^2,\qquad \partial_t\partial_u^2,\qquad \partial_u^4,
\end{equation}
with respective leading coefficients
\begin{equation}
t^2(64t-1)\,,\quad -u(128tu+64t-1),\quad \text{and}\quad u^2(u+1)(64tu-1)(64tu+64t-1)(128tu+64t-1).
\end{equation}

At $p=(-1/64,1)$ these coefficients take the values $-1/2048$, $4$, and $-48$, respectively. Hence they are units in the local ring at $p$, so the initial ideal is unchanged locally and the standard monomials
\begin{equation}
1,\quad \partial_u,\quad \partial_u^2,\quad \partial_u^3,\quad
\partial_t,\quad \partial_t\partial_u
\end{equation}
form a local basis of the rank-six differential module. In particular, $1,\partial_t,\partial_u$ remain independent at $p$. 
By the $D$-module criterion of Section~\ref{sec:infinitesimal_torelli}, their classes give linearly independent tangent derivatives in $\gr_F^2$, so infinitesimal Torelli holds at $p$. 
Since $L_{(1,-1,0)}$  and $L_{(1,0,1)}$ are transverse Hodge divisors, Proposition~\ref{prop:criterion} then shows that $p$ is a Hodge point.

There is an alternative direct numerical way to certify the infinitesimal-Torelli condition. Choose an integral basis $\{\gamma_1,\ldots,\gamma_6\}$ of $\mathcal V_p$ and form the $3\times6$ period matrix whose rows are the periods of the holomorphic form $\omega$ and its covariant derivatives $\nabla_{\partial_t}\omega$ and $\nabla_{\partial_u}\omega$ over these cycles. Infinitesimal Torelli at $p$ is equivalent to this matrix having rank three. Thus it suffices to exhibit one $3\times3$ minor which is nonzero. In the present example the relevant periods can be evaluated with certified precision bounds; an interval enclosure for a suitable minor that is separated from zero then gives a rigorous numerical certificate for infinitesimal Torelli. This provides an independent check of the Gröbner-basis argument above.

\begin{corollary}\label{cor:aesz36}
For the two-parameter variation associated with \eqref{eq:aesz36-period}, the point $(-1/64,1)$ is a Hodge point. In particular, the fibre of $\AESZ_{\#36}$ at $t=-1/64$ has a rank-two attractor summand of type $(1,0,0,1)$.
\end{corollary}

\subsection{Splitting from global monodromy}\label{sec:global_monodromy}

There is a second way to see that the two $(0,1,1,0)$ pieces split off in different directions. 
A notebook reproducing the computations done in this section is available at \cite{Pichon-PharabodZenodo_2026}.
A $D$-module computation also gives the change-of-basis matrix between the cyclic bases
\begin{equation}
1,\partial_t,\ldots,\partial_t^5
\qquad\text{and}\qquad
1,\partial_u,\ldots,\partial_u^5.
\end{equation}
Starting from a base point $(t_b,u_b)$ close to $p$, one can transport a period matrix to $(t_b,1)$ and recover numerically the rank-two factor on $L_{(1,-1,0)}$. 
Computing the integral monodromy representation on $H_3$ then certifies that the restricted representation splits into irreducible blocks of ranks four and two, and identifies the rank-two block with the expected elliptic factor. 
Repeating the computation in the other coordinate direction gives the rank-two factor on $L_{(1,0,1)}$ and verifies that the two factors are distinct. 
We record below the monodromy matrices computed using the method of \cite{Pichon-PharabodTelen_2025} on the parabolic homology of the toric hypersurface realisations of the threefold.

For a line $u=u_0$ with $u_0$ close to $1$, let $\gamma_i$ be positively oriented loops around the singular values in the $t$-fibre, and write $T_i=\rho(\gamma_i)$ in the integral basis used for the computation. 
Denote the discriminant components by
\begin{equation}
\begin{gathered}
C_0:u=0\,,\qquad C_1:t=0\,,\qquad C_2:u+1=0\,,\qquad C_3:64t-1=0\\
C_4:64tu-1=0\,, \qquad C_5:64tu+64t-1=0\,.
\end{gathered}
\end{equation}
The line $p(s) =(s, u_0)$ intersects $C_i$ for $i=1,3,4,5$ at $s=0$, $1/64$, $1/(64u_0)$, and $1/[64(u_0+1)]$, respectively. With $T_1,T_3,T_4,T_5$ corresponding to these components we obtain
\begingroup\footnotesize
\begin{equation*}
T_3=\begin{pmatrix}
1&\text{-}8&\text{-}12&\text{-}8&\text{-}112&128\\
0&19&27&18&252&\text{-}288\\
0&\text{-}8&\text{-}11&\text{-}8&\text{-}112&128\\
0&2&3&3&28&\text{-}32\\
0&\text{-}12&\text{-}18&\text{-}12&\text{-}167&192\\
0&\text{-}10&\text{-}15&\text{-}10&\text{-}140&161
\end{pmatrix},\qquad
T_4=\begin{pmatrix}
9&\text{-}4&\text{-}10&4&\text{-}24&24\\
\text{-}4&3&5&\text{-}2&12&\text{-}12\\
8&\text{-}4&\text{-}9&4&\text{-}24&24\\
0&0&0&1&0&0\\
4&\text{-}2&\text{-}5&2&\text{-}11&12\\
4&\text{-}2&\text{-}5&2&\text{-}12&13
\end{pmatrix},
\end{equation*}
\begin{equation*}
T_5=\begin{pmatrix}
5&\text{-}4&\text{-}7&\text{-}2&\text{-}24&24\\
12&\text{-}11&\text{-}21&\text{-}6&\text{-}72&72\\
8&\text{-}8&\text{-}13&\text{-}4&\text{-}48&48\\
4&\text{-}4&\text{-}7&\text{-}1&\text{-}24&24\\
\text{-}20&20&35&10&121&\text{-}120\\
\text{-}16&16&28&8&96&\text{-}95
\end{pmatrix},\qquad
T_1=\begin{pmatrix}
13&\text{-}16&\text{-}28&\text{-}8&\text{-}128&136\\
\text{-}14&19&32&12&154&\text{-}164\\
10&\text{-}6&\text{-}15&12&\text{-}34&36\\
\text{-}1&5&6&11&47&\text{-}50\\
6&\text{-}12&\text{-}18&\text{-}20&\text{-}119&128\\
5&\text{-}9&\text{-}14&\text{-}14&\text{-}90&97
\end{pmatrix}.
\end{equation*}
\endgroup
The monodromy at infinity is then
\begin{equation}
T_\infty=(T_1T_5T_4T_3)^{-1}.
\end{equation}
As $u_0\to1$, the singular values corresponding to $C_3$ and $C_4$ coalesce. Writing $T_{34}=T_4T_3$ for the resulting local monodromy, the subspace generated by
\begin{equation}
v_1=(2,0,4,2,-3,-2),\qquad v_2=(6,-10,6,-1,7,6)
\end{equation}
is invariant under $\langle T_{34},T_5,T_1\rangle$. On this rank-two subspace the induced matrices are
\begin{equation}
\overline T_{34}=\begin{pmatrix}1&0\\4&1\end{pmatrix},\qquad
\overline T_5=\begin{pmatrix}1&0\\0&1\end{pmatrix},\qquad
\overline T_1=\begin{pmatrix}2&-1\\1&0\end{pmatrix},\qquad
\overline T_\infty=\begin{pmatrix}0&1\\-1&-2\end{pmatrix}.
\end{equation}
This gives an independent check that the rank-two summand is the Legendre elliptic factor.

Similarly, the line $p'(s) = (t_0,s)$ intersects $C_i$ for $i=0,2,4,5$ at $s=0$, $-1$, $1/(64t_0)$, and $1/(64t_0)-1$, respectively. With the monodromy matrices $U_0,U_2,U_4,U_5$ corresponding to these components we obtain, in the same basis as before,
\begingroup\footnotesize
\begin{equation*}
U_0=\begin{pmatrix}
1 & \text{-}2 & \text{-}2 & 8 & 8 & \text{-}8 \\
0 & 5 & 4 & \text{-}8 & 0 & 0 \\
\text{-}4 & 4 & 9 & 16 & 68 & \text{-}72 \\
\text{-}2 & 4 & 6 & 5 & 34 & \text{-}36 \\
2 & \text{-}6 & \text{-}8 & \text{-}4 & \text{-}41 & 44 \\
1 & \text{-}4 & \text{-}5 & \text{-}2 & \text{-}25 & 27
\end{pmatrix},\qquad
U_2=\begin{pmatrix}
13 & \text{-}24 & \text{-}36 & 24 & \text{-}96 & 96 \\
\text{-}14 & 29 & 42 & \text{-}28 & 112 & \text{-}112 \\
14 & \text{-}28 & \text{-}41 & 28 & \text{-}112 & 112 \\
1 & \text{-}2 & \text{-}3 & 3 & \text{-}8 & 8 \\
4 & \text{-}8 & \text{-}12 & 8 & \text{-}31 & 32 \\
4 & \text{-}8 & \text{-}12 & 8 & \text{-}32 & 33
\end{pmatrix},
\end{equation*}
\begin{equation*}
U_4=\begin{pmatrix}
1 & 0 & 0 & 0 & 0 & 0 \\
0 & 7 & 9 & 6 & 72 & \text{-}84 \\
0 & 4 & 7 & 4 & 48 & \text{-}56 \\
0 & 4 & 6 & 5 & 48 & \text{-}56 \\
0 & \text{-}6 & \text{-}9 & \text{-}6 & \text{-}71 & 84 \\
0 & \text{-}4 & \text{-}6 & \text{-}4 & \text{-}48 & 57
\end{pmatrix},\qquad
U_5=\begin{pmatrix}
1 & 0 & 3 & 42 & 144 & \text{-}168 \\
0 & 1 & 1 & 14 & 48 & \text{-}56 \\
0 & 0 & 5 & 56 & 192 & \text{-}224 \\
0 & 0 & 2 & 29 & 96 & \text{-}112 \\
0 & 0 & \text{-}3 & \text{-}42 & \text{-}143 & 168 \\
0 & 0 & \text{-}2 & \text{-}28 & \text{-}96 & 113
\end{pmatrix}.
\end{equation*}
\endgroup
The monodromy at infinity is then
\begin{equation}
U_\infty=(U_5U_4U_2U_0)^{-1}.
\end{equation}
As $t_0\to-1/64$, the singular values corresponding to $C_2$ and $C_4$ coalesce. Writing $U_{24}=U_4U_2$ for the resulting monodromy, the subspace generated by
\begin{equation}
v_3=(0, 4, -2, -1, -2, -2),\qquad v_4=(-6, 0, 0, 4, 0, 1)
\end{equation}
is invariant under $\langle U_{24},U_5,U_0\rangle$. On this rank-two subspace the induced matrices are
\begin{equation}
\overline U_{0}=\begin{pmatrix}5 & -8 \\2 & -3\end{pmatrix},\qquad
\overline U_{24}=\begin{pmatrix}21 & -50 \\8 & -19\end{pmatrix},\qquad
\overline U_5=\begin{pmatrix}1 & 0 \\0 & 1\end{pmatrix},\qquad
\overline U_\infty=\begin{pmatrix}-7 & 18 \\-2 & 5\end{pmatrix}.
\end{equation}
To conclude that there is indeed a Hodge point, it suffices to check that $\langle v_1, v_2, v_3, v_4\rangle$ has rank 4.

\subsection{Splitting from local monodromy}
In this section, we present a proof of the splitting of $\mathcal V$ along $L_{(1,0,1)}$ that only requires knowledge of the \emph{local} monodromy at the critical values.
Assume we have a candidate $\mathcal H$ for a rank $2$ subvariation $\mathcal V''$ along a divisor $D\subset S$.
Define $\mathrm{ih}^j := \mathrm{ih}^j(\mathbb P^1, \mathcal H^\vee\otimes\mathcal V)$ the rank of the $j$-th intersection cohomology group.
Euler--Poincaré for $\mathcal H^\vee\otimes \mathcal V$ takes the form
\begin{equation}
\mathrm{ih}^0 - \mathrm{ih}^1 + \mathrm{ih}^2 = \chi(\mathbb P^1)\operatorname{rk}(\mathcal H^\vee\otimes \mathcal V) - \sum_{\sigma\in \Sigma\cap D} \operatorname{rk}(T_{\sigma}-\operatorname{Id}) = 24-\sum_{\sigma\in \Sigma\cap D} \delta_\sigma\,,
\end{equation}
where $\delta_\sigma =\operatorname{rk}(T_{\sigma}-\operatorname{Id})$ is the \emph{rank drop} of the monodromy $T_\sigma$ at $\sigma$. 
Let $\delta = \sum_{\sigma} \delta_\sigma$.
As $\mathcal H$ and $\mathcal V$ are self-dual, we have that $\mathrm{ih}^0 = \mathrm{ih}^2$.
This implies the following proposition.
\begin{proposition}\label{prop:splitting_from_rank_drops}
Writing $D^*:= D\setminus \Sigma$, suppose that
\begin{itemize}
\item $\mathcal H$ is not isotrivial;
\item $\exists \sigma\in \Sigma$ such that the Jordan type of the monodromy of $\mathcal V$ around $\sigma$ does not contain two copies of the Jordan type of the monodromy of $\mathcal H$ around $\sigma$;
\item $\delta < 24$.
\end{itemize}
Then $\mathcal H$ is a (rational) subvariation of $\mathcal V$.
\end{proposition}
\begin{proof}
The first hypothesis implies absolute irreducibility of $\mathcal H$, hence by Schur's lemma any morphism $
\mathcal H\to \mathcal V$ is an embedding, with image a direct summand \cite[(4.2.6)]{Deligne_1971}. It follows that $\mathcal V = (K\otimes \mathcal H)\oplus \mathcal V'$ with $K$ a $\Q$-vector space and $\operatorname{Hom}_{\pi_1(D^*)}(\mathcal H, \mathcal V') = \{0\}$.

Setting ${\mathcal L} = {\mathcal V }\otimes {\mathcal H}^\vee$, Schur's lemma yields $H^0(D^*, \mathcal L) = K$, which puts a weight 0 Hodge structure on $K$ by the theorem of the fixed part.
If $K$ were to have rank greater than $1$, then the resulting embedding $\mathcal H\oplus \mathcal H \hookrightarrow \mathcal V$ would contradict the second hypothesis.
On the other hand, the third hypothesis ensures that $H^0(D^*, \mathcal L)$ is nonzero.
It follows that $K$ is a rank $1$ (in particular pure) type $(0,0)$ Hodge structure.
Its generator is clearly an embedding $\mathcal H\to \mathcal V$ of variations of Hodge structure.
Invoking once more [loc. cit.] finishes the proof.
\end{proof}

The main point is that all the hypotheses of Proposition~\ref{prop:splitting_from_rank_drops} can be checked directly from the local monodromy of $\mathcal H^\vee\otimes\mathcal V$ at the singular values.
The local monodromies along the different intersection points of $L_{(1,0,1)}$ with $\Sigma$ and the corresponding rank drops are tabulated in Table~\ref{tab:rank_drops}.
In particular we see that the total rank drop is $6+6+2+8 = 22$, so that Proposition~\ref{prop:splitting_from_rank_drops} implies that $A_4\boxtimes s^{1/2}$ is a subvariation of $\mathcal V|_{L_{(1,0,1)}}$.

\begin{table}[ht]
\centering
\begin{tabular}{ccccc}
\toprule
$\sigma$ & \thead{Monodromy\\ of $\mathcal V|_{L_{(1,0,1)}}$} & \thead{Monodromy \\of $A_4\boxtimes s^{1/2}$} & $T_\sigma$ & $\delta_\sigma$\\
\midrule
$\sigma_0$ & $J(2)^{\oplus3}$ & $J(2)$ & $J(3)^{\oplus3}\oplus \mathrm 1^{\oplus3}$  & $6$\\
$\sigma_{24}$ & $J(2)^{\oplus2}\oplus \mathrm 1^{\oplus2}$ & $J(2)$ & $J(3)^{\oplus2}\oplus J(2)^{\oplus2} \oplus\mathrm 1^{\oplus2}$  & $6$\\
$\sigma_5$ & $J(2)\oplus \mathrm 1^{\oplus4}$ & $1^{\oplus2}$ & $J(2)^{\oplus2}\oplus  \mathrm 1^{\oplus8}$  & $2$\\
$\sigma_\infty$ & $-J(4)\oplus -J(2)$ & $-J(2)$ & $J(5)\oplus J(3)^{\oplus2} \oplus \mathrm 1$  & $8$\\
\bottomrule
\end{tabular}
\caption{Local monodromies and rank drops of the singular points of $L_{(1,0,1)}$. $J(n)$ indicates a Jordan block of size $n$, and the singularities follow the notation of Section~\ref{sec:global_monodromy}.}
\label{tab:rank_drops}
\end{table}

This yields yet another, more elementary, proof of the splitting.
However, this approach does not directly prove that infinitesimal Torelli holds at the Hodge point, and its scope is more limited: for example, this approach fails for the divisor $t=-1$ of Family $17'$ (see Table~\ref{tab:hodge_divisors}), for which the rank drops at the  different fibres are $10$, $6$, $2$, $6$ and $9$, yielding the value $\delta=33$, which does not allow us to apply Proposition~\ref{prop:splitting_from_rank_drops} despite the splitting of Hodge structures along this divisor.

\subsection{The elliptic factor at the Hodge point}

When $t_0$ is set to $-1/64$, the order-6 Picard--Fuchs equation $\mathcal L\in \mathbb Q(t,u)\langle \partial_u\rangle$ along a generic line $t=t_0$ specialises to the symmetric sum of a square-root twist of $\AESZ_{\#36}$ and the order $2$ operator
\begin{equation}
4(u^2 + u)\partial_u^2 + 4(2u + 1)\partial_u + 1\,,
\end{equation}
which after scaling by $-16$ is none other than the Legendre operator.
This observation allows us to identify, at least up to isogeny, the $(0,1,1,0)$ component of the Hodge point as the Hodge structure of the corresponding elliptic fibre of the Legendre family.
We can check that this fibre has complex multiplication with endomorphism field $\mathbb Q[i]$.

\section{A nonlinear example: AESZ\#34}
\label{sec:aesz34}

For AESZ\#34, we start with the bivariate period function
\begin{align}
\label{eq:aesz34-period}
f(t,v) &= \sum_{n=0}^\infty \sum_{i+j+k+l+m=n}\binom{n}{i,j,k,l,m}^2 t^{n-k}v^k\\
&= \oint \frac{1}{1-(t(x_1+x_2+x_3+x_4)+v)(1+x_1^{-1}+x_2^{-1}+x_3^{-1}+x_4^{-1})}\frac{\dd x_1\dd x_2\dd x_3\dd x_4}{x_1x_2x_3x_4}\,.
\end{align}
so that the original AESZ period function is $f(t,t)$.
In these coordinates, computing the D-ideal shows that the discriminant has six components, given by the equations:
\begin{equation}
\begin{gathered}
t =0\,,\quad  v=0\,,\quad v=1\,, \\
256 t^2-32 t v-32 t+v^2-2 v+1=0\,,\quad 16 t^2-8 t v-8 t+v^2-2 v+1 =0\,,
\end{gathered}
\end{equation}
and the line at infinity.
After the change of coordinates $t=x^2$ and $v=y^2$, the discriminant transforms into an arrangement of 11 lines. 
Tracking lines and conics that intersect this line arrangement in a non-generic way, and then pushing them down to the initial coordinates, we find 6 Hodge divisors:
\begin{equation}
\begin{gathered}
t=v\,,\qquad 64t=(v-1)^2\,,\qquad t=1\,,\qquad 64tv= (v - 1)^2\\
8 t + 1=v\,,\quad \text{and}\quad -8 t + 1=v \,.
\end{gathered}
\end{equation}

\begin{figure}[ht]
\centering
\includegraphics[width=.45\linewidth]{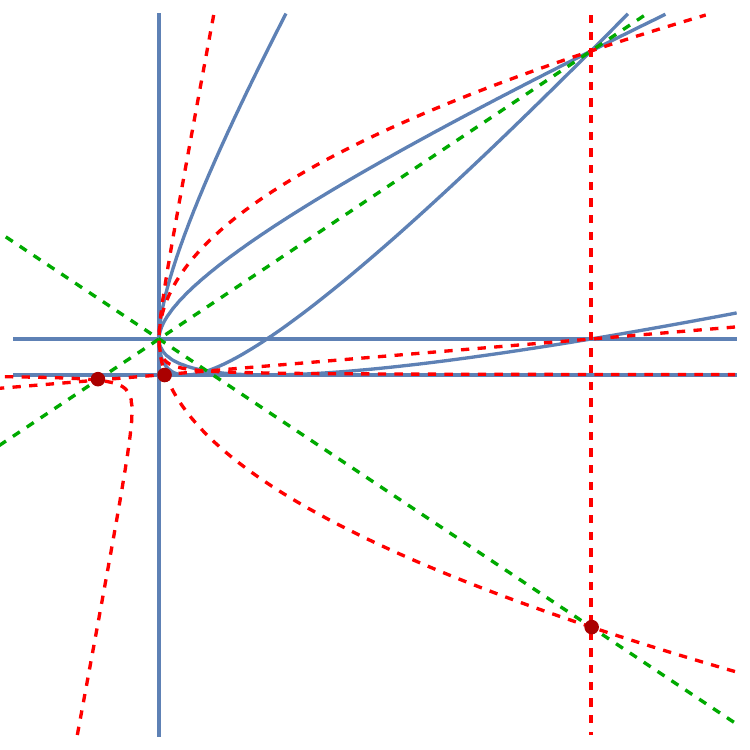}
\includegraphics[width=.45\linewidth]{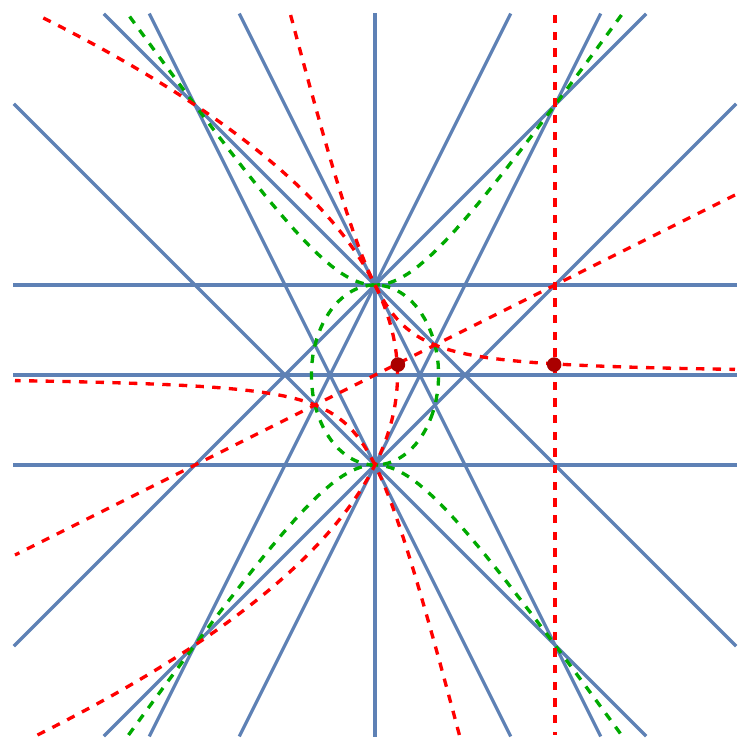}
\caption{The $tv$-discriminant (left) and $xy$-discriminant (right) of $\AESZ_{\#34}$ (blue), the Hodge divisors (dashed) with rank 4 piece $\AESZ_{\#34}$ (red) and the orphan $\mathcal O$ (green), and the Hodge points (dark red).}
\label{fig:aesz34-discriminant}
\end{figure}

Along each of the first four divisors, the specialised order-six operator is the symmetric sum of the irreducible rank-four operator $\AESZ_{\#34}$ and the rank-two operator $c$ (up to scaling and a gauge transform). 
Along each of the last two divisors it is the symmetric sum of the irreducible rank-four operator $\mathcal O$ and the rank-two operator $a$ (again, up to scaling and a gauge transform), where $\mathcal O$ is the ``orphan'' operator
\begin{equation}\label{eq:orphan_aesz36}
\begin{gathered}
\mathcal O = \Theta^2(4 \Theta^2-1) +5t  (2 \Theta+1)^2 (3 \Theta^2+3 \Theta+2)+8t^2 (\Theta+1)^2 (24 \Theta^2+48 \Theta+23) \\
\qquad- 256 t^3 (\Theta+1)^2 (\Theta+2)^2\,.
\end{gathered}
\end{equation}

Proposition~\ref{prop:dmodule-splitting} therefore identifies all six divisors above as Hodge divisors, with splittings of type $(1,1,1,1)\oplus (0,1,1,0)$. Applying the transverse-intersection criterion of Proposition~\ref{prop:criterion} to the corresponding certified intersections yields the six Hodge points
\begin{equation}
(-1/7,-1/7)\,,\quad (1,33\pm 8\sqrt{17})\,,\quad (33\pm 8\sqrt{17},33\pm 8\sqrt{17}) \quad \text{and} \quad(1,-7)\,.
\end{equation}
This implies in particular the following corollary, which is one of the results of Theorem~\ref{thm:hodge_points}.

\begin{corollary}\label{cor:aesz34}
Let $\phi_\pm = 33\pm8\sqrt{17}$.
The $\AESZ_{\#34}$ fibres at $t=-1/7$ and $t=\phi_\pm$ have rank-two attractor summands of type $(1,0,0,1)$.
Furthermore, the summand at $t=-1/7$ is shared with the fibre of $\mathcal O$ at $-1/7$.
\end{corollary}

\section{A singular example: AESZ\#238}
For $\AESZ_{\#238}$, we start with the bivariate period function
\begin{align}
\label{eq:aesz238-period}
f(t,u) &= \sum_{n=0}^\infty \sum_{k=0} \binom{2n}{n} \binom{n}{k}\binom{n+k}{n}\binom{2n+2k}{n+k}\binom{2n+k}{2n-k} t^{n} u^k\\
&= -\oint\frac{\dd x_1\dd x_2\dd x_3\dd x_4}{H^2\frac{tu}{x_3}+H^2\frac{t}{x_4(1+x_2)}-x_1x_2x_3x_4}\,,
\end{align}
where $H = \prod_{i=1}^4(1+x_i)$.

\begin{figure}[ht]
\centering
\includegraphics[width=.54\linewidth]{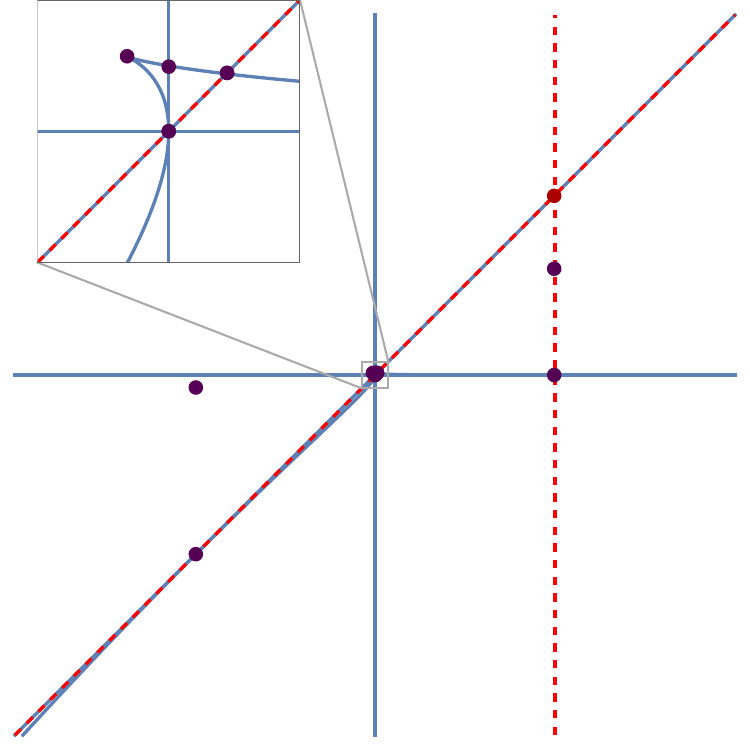}
\caption{The discriminant of $\AESZ_{\#238}$ in the coordinates $t$ and $v=ut$ (blue), the singular points of the discriminant (purple) and the two Hodge lines (dashed red).}
\label{fig:aesz238-discriminant}
\end{figure}

The singular locus of the corresponding $D$-module is the vanishing locus
\begin{equation}
    t (1+4 t) (u-1) u Q=0
\end{equation} 
where
\begin{equation*}
        Q =(u - 1) ((1 + 4 t)^3 + 64 t^3u(u - 2)) + 8 t u (19 - 17 u - 2 t (68 + 41 u - u^2))\,.
\end{equation*}
The discriminant in the coordinates $t$ and $v=ut$ is represented in Figure~\ref{fig:aesz238-discriminant}.

In particular the original AESZ line $A:u=1$ is contained in the discriminant.
A variation of limit mixed Hodge structure is induced on this component, and the weight filtration can be recovered from the monodromy as follows.
The monodromy around the component $A$ is a simple conifold, i.e., it can be represented by a matrix $M_A = I_6+N_A$ where $N_A^2=0$ and $\operatorname{rank} N_A = 1$.
The monodromy weight filtration gives
\begin{equation}
W_2 = \operatorname{im} N_A\,,\quad W_3 = \ker N_A\,,\quad\text{and } W_4 = \mathcal V|_A\,.
\end{equation}
In particular $\dim \operatorname{Gr}_3^W = 4$ and the corresponding pure weight-3 Hodge structure has Hodge numbers $(1,1,1,1)$. 
This is the variation of $\AESZ_{\#238}$ carried by $A$.

Another Hodge divisor is given by the line $B:16t=1$.
On this divisor, the rank 6 variation $\mathcal V|_B$ splits into the symmetric sum of the rank $4$ variation $\mathcal V_4$ of $\AESZ_{\#288}$ and the rank $2$ variation $\mathcal V_2$ associated to the family of elliptic curves with $j$-invariant $1728/(1-6912s)$, or equivalently the  extremal elliptic surface with fibres $III+I_1+IV^*$.
In particular the monodromy around $A$ splits into $N_A=N_2\oplus N_4$ on the components of rank $2$ and $4$.
A direct computation shows that $\mathcal V_2$ is smooth at the intersection with $A$, so that $N_2=0$.
This implies that the weight $3$ graded piece is 
\begin{equation}
\operatorname{Gr}_3^W(\mathcal V_B) = \operatorname{Gr}_3^W(\mathcal V_4) \oplus \mathcal V_2\,.
\end{equation}

We therefore have that $\dim \operatorname{Gr}_3^W(\mathcal V_4)=2$, which in turn implies that the Hodge structure at the intersection point $p=A\cap B$ splits into types $(1,0,0,1)\oplus (0,1,1,0)$.
In other words, $p$ is a Hodge point of $\AESZ_{\#238}$.

\section{An unresolved example: AESZ\#111}
\label{sec:aesz111}

We consider the period function
\begin{equation}\label{eq:aesz111-period}
f(t,u)=\sum_n\sum_k 4^{n-k}\binom{2k}{k}^{2}\binom{2n}{n}^{2}
\binom{2n-2k}{n-k}t^nu^k
\end{equation}
which can be expressed as the residue of
\begin{equation}\label{eq:aesz111-residue}
\frac{x_1x_2}{\alpha(x_1,x_2,x_3,x_4;t,u)\,\beta(x_1,x_2,x_5;t)},
\end{equation}
where
\begin{align*}
\alpha&=(1+x_1)^2(1+x_2)^2(1+x_3)^2(1+x_4)^2tu-x_1x_2x_3x_4,\\
\beta&=4(1+x_1)^2(1+x_2)^2(1+x_5)^2t-x_1x_2x_5.
\end{align*}
Restricting \eqref{eq:aesz111-period} to the divisor $u=1$ yields $\AESZ_{\#111}$, which is the Hadamard product of the elliptic families $A$ and $e$, giving it in particular a realisation as a family of threefolds.
However, compared to the previous examples, the equation produced in \eqref{eq:aesz111-residue} is not that of a threefold, but of a fourfold.

The singular locus of the $D$-module corresponding to \eqref{eq:aesz111-period} is the line arrangement:
\begin{equation}
t  u (u - 1)(256 tu-1)(256 t-1)=0.
\end{equation}
In particular the AESZ line is a component of the singular locus, but only mildly so: the monodromy around it has order 2.
Passing to the double cover $u = 1+\tilde u^2$ renders monodromy around the component $\tilde u=0$ trivial, and thus resolves the singularity.

\begin{figure}[ht]
\centering
\includegraphics[width=.45\linewidth]{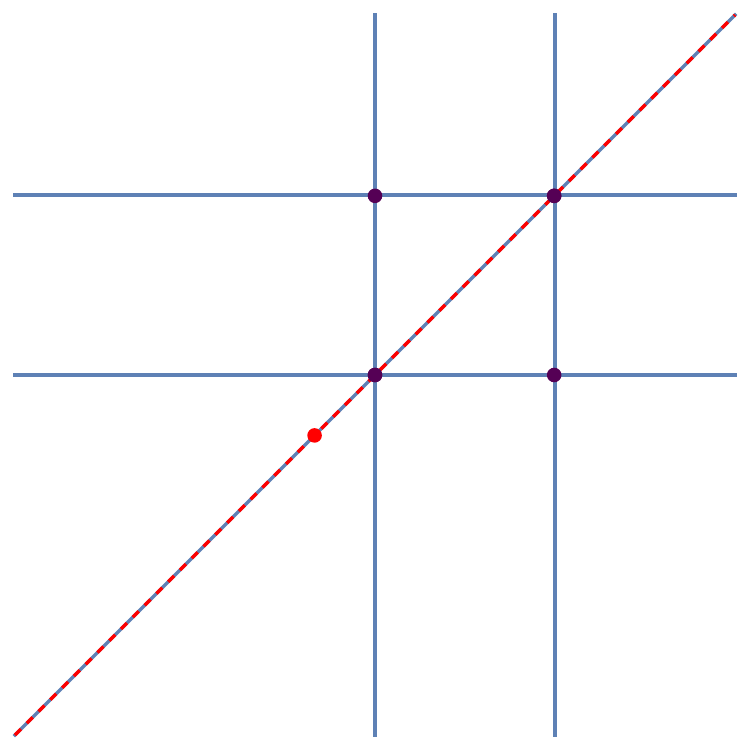}
\caption{The singular locus of the $D$-module associated to \eqref{eq:aesz111-period} in the coordinates $t$ and $v=tu$. The red point is the candidate Hodge point and the dashed red line is the AESZ line.}
\label{fig:aesz111}
\end{figure}

Along $u=1$, the specialised order-six operator is the symmetric sum of AESZ\#111 and the Legendre family $A$; Proposition~\ref{prop:dmodule-splitting} therefore identifies this locus as a Hodge divisor. 
At the candidate Hodge point, the corresponding fibre of $A$ is $-1/12288$, and numerical computations indicate that a second rank-two factor splits off. 

Numerical and arithmetic evidence from $\AESZ_{\#111}$ suggests that the point $p=\left(-1/768,1\right)$ is a Hodge point.
In light of Section~\ref{sec:discriminant_monodromy}, a Hodge divisor certifying this Hodge point would have to be an algebraic curve that is rigid with respect to its intersection with the four lines of the discriminant, and that passes through the candidate Hodge point.
The simplicity of the picture makes it easy to see that conics and lines are not possible.

\section{Summary of Hodge divisors and proof of Theorem~\ref{thm:hodge_points}}
\label{sec:remaining-certified}

\begin{table}[ht]
\footnotesize
\centering
\makebox[\textwidth][c]{
\begin{tabular}{cccccc}
\toprule
\multirow{ 2}{*}{Family} & \multirow{ 2}{*}{Hodge divisor} & \multicolumn{2}{c}{Parametrisation} & \multirow{ 2}{*}{$\mathcal L_2$} & \multirow{ 2}{*}{$\mathcal L_4$}\\
&&t&u&\\
\midrule
\multirow{ 3}{*}{17'}&$u=1$ & $s$ & $1$ & $B_{-1}(s^2)$ & $\AESZ_{\#17}$\\
 & $t=-1$ & $-1$ & $-1/s$ & $B_{-1}(s^2)\boxtimes s$ & $\AESZ_{\#17}\boxtimes \,s$\\
 & $ut=-1$ & $-8s$ & $1/(8s)$ & $A_{8}\boxtimes s^{-1}$ & $\AESZ_{\#100}\boxtimes \,s$\\
\midrule
\multirow{ 3}{*}{22'}&$u=1$ & $s$ & $1$ & $b_{-1}$ & $\AESZ_{\#22}$\\
 & $t=-1$ & $-1$ & $-1/s$ & $b_{-1}\boxtimes s$ & $\AESZ_{\#22}\boxtimes \,s$\\
 & $ut=-1$ & $-8s$ & $1/(8s)$ & $A_{8}\boxtimes s^{-1}$ & $\AESZ_{\#100}\boxtimes \,s$\\
\midrule
\multirow{ 5}{*}{34'}&$u=1$ & $s$ & $1$ & $c$ & $\AESZ_{\#34}$\\
 & $t=1$ & $1$ & $1/s$ & $c\boxtimes s$ & $\AESZ_{\#34}\boxtimes s$\\
 & $(ut-1)^2=64ut^2$ & $(s - 1)^2/(64s)$ & $64/(s - 1)^2$ & $c\boxtimes s^2(s-1)^4$ & $\AESZ_{\#34}\boxtimes\, s(s-1)$\\
 & $(ut-1)^2=64t$ & $(s-1)^2/(64s^2)$ & $64s/(s-1)^2$ & $c\boxtimes(s-1)^{2} $ & $\AESZ_{\#34}\boxtimes\, s^2/(s-1)$\\
 & $ut=8t+1$ & $s$ & $8 + 1/s$ & $a_{-1} $ & $\mathcal O$\\
 & $ut=-8t+1$ & $s/(1 + 8 s)$ & $1/s$ & $a_{-1}\boxtimes(8s+1)^2$ & $\mathcal O\boxtimes(8s+1)$\\
\midrule
\multirow{ 3}{*}{36'}&$u=1$ & $s$ & $1$& $A_{4}$& $\AESZ_{\#36}$\\
 & $64t=-1$& $-1/64$ & $-1/(64s)$& $A_{4}\boxtimes s^{1/2}$& $\AESZ_{\#36}\boxtimes \,s^{1/2}$\\
 & $64ut=-1$& $1/(64^2s)$ & $-64s$& $A_{4}\boxtimes s^{-1/2}$& $\AESZ_{\#36}\boxtimes \,s^{1/2}$\\
\midrule
\multirow{ 3}{*}{55'}&$u=1$ & $s$ & $1$ & $C_{-1}$ & $\AESZ_{\#55}$\\
 & $16t=1$ & $1/16$ & $1/(16s)$ & $C_{-1}\boxtimes s^{1/2}$ & $\AESZ_{\#55}\boxtimes \,s^{1/2}$\\
 & $16ut=1$ & $1/(16^2s)$ & $16s$ & $C_{-1}\boxtimes s^{-1/2}$ & $\AESZ_{\#55}\boxtimes \,s^{1/2}$\\
\midrule
\multirow{ 3}{*}{107'}&$u=1$ & $s$ & $1$ & $d_4$ & $\AESZ_{\#107}$\\
 & $32t=-1$ & $-1/32$ & $-32 s/(32 s-1)$ & $A_{-1}\boxtimes (32s+1)^{-1/2}$ & $\mathcal O'$\\
 & $32ut=-1$ & $s/(32 s-1)$ & $-(32 s-1)/(32 s)$ & $A_{-1}\boxtimes s(32s+1)^{1/2}$ & $\mathcal O'$\\
\midrule
\multirow{ 3}{*}{101'}&$u=1$ & $s$ & $1$ & conifold& $\AESZ_{\#101}$\\
 & $t=1$ & $1$ & $1/(256s)$ & -- & $\AESZ_{\#231}$\\
 & $t=-1$ & $-1$ & $(256 s - 1)/(256 s)$ & -- & $\AESZ_{\#387}\boxtimes\, s^{1/2}$\\
\midrule
\multirow{ 2}{*}{238'}&$u=1$ & $s$ & $1$ & conifold& $\AESZ_{\#238}$\\
 & $16t=1$ & $1/16$ & $4096s$ & -- & $\AESZ_{\#288}$\\
\bottomrule
\end{tabular}
}
\caption{Proven Hodge divisors of the 2-parameter extension of Calabi--Yau operators given in Table~\ref{tab:2param-extensions}.}
\label{tab:hodge_divisors}
\end{table}

\begin{table}[ht]
\centering
\footnotesize
\makebox[\textwidth]{
\begin{tabular}{ccc}
\toprule
Family & \thead{Binomial sum  representation  \\Integrand of period representation}& \thead{Parabolic\\ rank}\\
\midrule
\multirow{2}{*}{17'}& $\displaystyle\sum_{n,k,l} \binom{n}{k}^{3}\binom{n-k}{l}^3 t^n u^k$ & \multirow{2}{*}{$8$}\\
& $(xyzw- txy(1+x)(1+y)(1+z)(1+w)(1+zw) - tu zw(1+x)(1+y))^{-1}$\\[1em]
\multirow{2}{*}{22'}& $\displaystyle\sum_{n,k} \binom{n}{k}^5 t^n u^k$ & \multirow{2}{*}{$6$}\\
& $(xyzw- t(u+xyzw)(1+x)(1+y)(1+z)(1+w))^{-1}$\\[1em]
\multirow{2}{*}{34'}& $\displaystyle\sum_n\sum_{i+j+k+l+m=n} \binom{n}{i,j,k,l,m}^2 t^n u^k$ & \multirow{2}{*}{$6$}\\
& $(xyzw-txyzw(x+y+z+w+u)(1+x^{-1}+y^{-1}+z^{-1}+w^{-1}))^{-1}$\\[1em]
\multirow{2}{*}{36'}& $\displaystyle\sum_{n,k} \binom{2n}{n}^2 \binom{n}{k} \binom{2k}{k}\binom{2n-2k}{n-k}t^n u^k$ & \multirow{2}{*}{$6$}\\
& $(xyzw - \bigl(w(1+z)^2u+z(1+w)^2\bigr)(1+y)^2(1+x)^2t)^{-1}$\\[1em]
\multirow{2}{*}{55'}& $\displaystyle\sum_{n,k}\binom{2n}{n}^2\binom{n}{k}^2\binom{2n}{2k}t^n u^k$ & \multirow{2}{*}{$6$}\\
& $(xyzw-t(uz^{-1}+zw)(1+x)^2(1+y)^2(1+z)^2(1+w))^{-1}$\\[1em]
\multirow{2}{*}{107'}& $\displaystyle\sum_{n,k,l}\binom{n}{k}\binom{2k}{k}\binom{2n-2k}{n-k}\binom{n}{l}\binom{2l}{l}\binom{2n-2l}{n-l} t^n u^k$ & \multirow{2}{*}{$8$}\\
& $(xyzw - t(uy(1+x)^2+x(1+y)^2)(z^2w+zw^2+4zw+z+w))^{-1}$\\[1em]
\multirow{2}{*}{101'}& $\displaystyle\sum_{n,k,l}\binom{n}{k}\binom{n}{l}\binom{n+k}{n}\binom{n+l}{n}\binom{n+l-k}{n}\binom{n}{l-k} t^n u^k$ & \multirow{2}{*}{$6$}\\
& $(xyzw - t\bigl(uw(1+x) + (1+z)\bigr)\,(1+x)(1+y)(1+w)(yz+y+z+w+1))^{-1}$\\[1em]
\multirow{2}{*}{238'}& $\displaystyle\sum_{n,k}\binom{2 n}{n} \binom{n}{k} \binom{k+n}{n} \binom{k+2 n}{2 n-k} \binom{2 k+2 n}{k+n} t^n u^k$ & \multirow{2}{*}{$8$}\\
& $(xyzw - t (1+w)^2 (1+x)^2 (1+y) (1+z)^2 (z^{-1}+u w^{-1} (1+w)^2 (1+y) (1+z) ))^{-1}$\\
\bottomrule
\end{tabular}
}
\caption{Two-parameter extensions of Calabi--Yau operators considered in Table~\ref{tab:hodge_divisors}. The annihilating D-ideal of each family defines a D-module of holonomic rank 6. The parabolic rank is that of the fibration obtained by projecting onto the coordinate $w$.}
\label{tab:2param-extensions}
\end{table}

The other examples are treated in exactly the same way.  
To avoid repeating essentially identical computations, we summarise the Hodge divisors found	 in Table~\ref{tab:hodge_divisors}.  
For each block, the listed divisors support symmetric-sum decompositions into irreducible factors $\mathcal L_2$ and $\mathcal L_4$. 
Proposition~\ref{prop:dmodule-splitting} therefore identifies them as Hodge divisors. 

Let us clarify some notation. 
The operators $A$-$D$ and $a$-$j$ are those denoted by the same letter in \textcite[p.~1231]{AlmkvistVanStraten_2023}.
For an operator $L$ with solution $\phi(s)$ and a scalar $\lambda$, the operator $L_{\lambda}$ is the one annihilating $\phi(\lambda s)$.
For an algebraic function $g$, the operator $L\boxtimes g$ is the one annihilating $g(s)\phi(s)$, and $L(g)$ is the one annihilating $\phi(g(s))$.

The operator $\mathcal O'$ is the orphan Calabi--Yau operator
\begin{equation}
\begin{aligned}
\Theta^2(\Theta-1)^2 &
+\frac{4}{3}  s \Theta^2 \left(124 \Theta^2-144 \Theta+65\right)
+2^7s^2 \left(1 + 5 \Theta + 34 \Theta^2 - 24 \Theta^3 + 88 \Theta^4\right)\\
+&\frac{2^{12}}{3}s^3 \Theta\left( 55 + 193 \Theta + 200 \Theta^2 + 296 \Theta^3\right)
+\frac{2^{19}}{3}s^4 \Theta\left(21 + 65 \Theta + 78 \Theta^2 + 46 \Theta^3\right)\\
+&2^{24}s^5 \Theta (1 + \Theta) (5 + 9 \Theta + 5 \Theta^2)
+\frac{2^{30}}{3}s^6 \Theta (1 + \Theta)^2 (2 + \Theta)\,,
\end{aligned}
\end{equation} and $\mathcal O$ is the one defined in \eqref{eq:orphan_aesz36}.

Applying Proposition~\ref{prop:criterion} to all smooth transverse intersections of pairs of divisors  of a given family gives the following theorem.
\begin{theorem}
\label{thm:further-hodge-points}
For each of the certified entries of Table~\ref{tab:certified_hodge_points}, the variation of Hodge structure of the indicated Calabi--Yau operator has a rational rank-two sub-Hodge structure of type $(1,0,0,1)$ at the specified parameter value.
\end{theorem}
Some of the entries of Table~\ref{tab:certified_hodge_points} come from pairs of equivalent Calabi--Yau operators.
Namely, $\AESZ_{\#17}$ and $\AESZ_{\#290}$ are equivalent under a Möbius transformation, and therefore the Hodge point we found for the former yields a Hodge point for the latter.
Similarly, the Hodge points of $\AESZ_{\#277}$ and $\AESZ_{\#118}$ are deduced from those of $\AESZ_{\#55}$ and $\AESZ_{\#22}$ respectively.

For reproducibility and exploration, we provide a Gröbner basis of $\Ann_f$ for all two-parameter variations $f(t,u)$ considered in this paper, as well as many others, at \cite{Pichon-PharabodZenodo_2026}.

\section{Zilber--Pink conjecture and outlook}
\label{sec:Zilber--Pink}

The Hodge divisors and Hodge points studied in this paper fit naturally into the framework of atypical intersections and the Zilber--Pink conjecture. 
Recall that, for a variation of Hodge structure with generic Mumford--Tate datum $(G,D)$, a special subvariety is called \emph{atypical} if its codimension in the base is strictly smaller than the codimension of the corresponding Mumford--Tate subdomain in $D$. 
The Zilber--Pink conjecture predicts that the atypical Hodge locus is a finite union of maximal atypical special subvarieties \cite[Conjecture 4.10]{BaldiUrbanik_2026}.

In our setting, the generic Mumford--Tate group is expected to be $\mathrm{Sp}_6$, with period domain $D$ of dimension $8$. 
The splitting
\[
(1,2,2,1)=(1,1,1,1)\oplus(0,1,1,0)
\]
defines a Mumford--Tate subdomain of dimension $5$, hence codimension $3$ in $D$. 
Since our Hodge divisors have codimension $1$ in the two-dimensional base $S$, they are atypical. Moreover, they are maximal atypical subvarieties, provided the Mumford--Tate group is as above. 
The theorem of Baldi--Klingler--Ullmo \cite{BaldiEtAl_2024}, establishing finiteness for the factorwise positive-period-dimensional part of the atypical Hodge locus, therefore implies that there are only finitely many Hodge divisors of this kind.

The situation for Hodge points is more subtle. At such a point, the further splitting
\[
(1,2,2,1)=(1,0,0,1)\oplus(0,1,1,0)
\oplus(0,1,1,0)
\]
defines an atypical intersection, both in $S$ and within any Hodge divisor containing the point. 
The Zilber--Pink conjecture predicts finiteness of the maximal atypical points not contained in positive-dimensional atypical loci. 
However, \cite{BaldiEtAl_2024} only establishes finiteness for atypical loci with positive dimension. 
It therefore does not apply to isolated Hodge points, and the finiteness of such points remains open in our setting.

Our method suggests a possible approach to this finiteness problem. 
Proposition~\ref{prop:criterion} gives a sufficient mechanism for producing Hodge points from transverse intersections of Hodge divisors. 
A natural converse question is whether a Hodge point lying on a Hodge divisor must also lie on a second, distinct Hodge divisor. 
An affirmative answer would reduce the finiteness of such points to that of Hodge divisors, since distinct algebraic curves have only finitely many intersections.

There is an important distinction between two types of Hodge points. Suppose that $p$ lies on a Hodge divisor $C$, and write
\[
\V_p=U\oplus W_1\oplus W_2,
\]
where $U$ has type $(1,0,0,1)$ and $W_1,W_2$ have type $(0,1,1,0)$. 
We call $p$ of type (A) if $W_1\not\simeq W_2$, and of type (B) if $W_1\simeq W_2$. 
Note that all the examples studied in the previous sections turn out to be of type (B).
In type (A), the two rank-two factors are distinguished, whereas in type (B) the isomorphism between them gives rise to additional rational splittings. 
This distinction is relevant to the possible extension of the splitting away from $p$.

To make the converse question more precise, suppose that $C$ carries the splitting
\[
\V|_C=\V'\oplus W_1
\]
and that, at a smooth point $p\in C$, the rank-four summand further decomposes as
\begin{equation}
\V'_p=U\oplus W_2
=(1,0,0,1)\oplus(0,1,1,0).
\end{equation}
Let $\omega$ be a local generator of $F^3\V$, and assume infinitesimal Torelli holds at $p$. If $x$ is tangent to $C$ and $y$ is transverse, then $\eta_x=\overline\nabla_{\partial_x}\omega_p$ lies in $F^2W_2$. Consequently, the composition
\begin{equation}
T_pS\longrightarrow\gr_F^2\V_p
\longrightarrow F^2W_2\cong\C
\end{equation}
has a one-dimensional kernel. 
This gives a distinguished first-order direction in which the rank-two summand $W_2$ might remain of type $(0,1,1,0)$. 
However, this is only a necessary first-order condition for the persistence of the full rational splitting, and the resulting direction need not be transverse to $C$.

In type (A), the distinction between the two rank-two factors makes this direction unique, provided a transverse direction preserving the second splitting exists. 
In type (B), there are countably many possible rational rank-two summands and corresponding first-order directions. 
Since there are only finitely many Hodge divisors, most of these infinitesimal directions cannot integrate to algebraic curves along which the corresponding splitting persists.

This leads to two related questions. 
First, under what conditions does a Hodge point of type (A) admit a transverse first-order deformation preserving the second splitting? 
Second, when such a direction exists, does it integrate to a Hodge divisor? 
The first question already imposes nontrivial restrictions on the infinitesimal variation of Hodge structure. 
In particular, the integrability relations for the period map constrain the possible derivatives of the two rank-two factors. 
The second question concerns the extension of an infinitesimal Hodge-theoretic condition to all orders.

The following statement illustrates the strong constraints that first-order considerations place on a type (A) Hodge point by the property of occurring as an intersection of two Hodge divisors.  Indeed, if one believes that Hodge points should integrate to Hodge divisors, then the following shows that type (A) points are exceedingly rare.

\begin{proposition}
Assume in Proposition~\ref{prop:criterion} that $\mathcal{V}''_p\not\cong\widetilde{\mathcal{V}}_p''$ as $\mathbb{Q}$-HS, so that $p$ is a type (A) Hodge point.  Then $\overline{\nabla}|_{\mathcal{V}'',p}\colon (\mathcal{V}''_p)^{1,0}\to (\mathcal{V}''_p)^{0,1}$ is zero (and so is $\overline{\nabla}|_{\widetilde{\mathcal{V}}''_p}$).
\end{proposition}

\begin{proof}
We decompose 
\begin{equation}\label{ta1}
V:=\mathcal{V}_p=U\oplus W_1\oplus W_2,
\end{equation}
where in the notation of Proposition~\ref{prop:criterion} $W_1=\mathcal{V}''_p$ and $W_2=\widetilde{\mathcal{V}}''_p$.  
Write $V^{3,0}=\langle e_6\rangle$, $V^{2,1}=\langle e_5,e_4\rangle$, $V^{1,2}=\langle e_3,e_2\rangle$, $V^{0,3}=\langle e_1\rangle$, with the generators chosen so that
\begin{itemize}[leftmargin=0.5cm]
\item the intersection form $Q=\mathrm{antidiag}\{-i,i,i,-i,-i,i\}$ and
\item $U=\langle e_1,e_6\rangle$, $W_1=\langle e_3,e_4\rangle$, and $W_2=\langle e_2,e_5\rangle$.
\end{itemize}
We can do this because the decomposition \eqref{ta1} is necessarily orthogonal in type (A).

Then $\mathfrak{g}=\mathfrak{sp}_6^{-1,1}$ inherits a weight zero Hodge structure with Hodge numbers $(1,2,5,5,5,2,1)$ and $$\mathfrak{g}^{-1,1}=\langle E_{25},\, E_{34},\, E_{35}+E_{24},\, E_{56}+E_{12},\, E_{46}+E_{13}\rangle,$$ where $E_{ij}$ means the transformation sending $e_j$ to $e_i$ and killing everything else.  Similarly, $\mathfrak{g}_6^{-2,2}$ has basis $E_{26}-E_{15}$, $E_{36}-E_{14}$, and $\mathfrak{g}_6^{-3,3}$ is $\langle E_{16}\rangle$.

Along $C$, the splitting of $\mathcal{V}$ into $\langle e_1,e_2,e_5,e_6\rangle\oplus \langle e_3,e_4\rangle$ remains intact.  This forces the image in $\mathfrak{g}^{-1,1}$ of the tangent vector to $C$ at $p$ under the differential of the period map to take the form 
$$v_1=(E_{56}+E_{12})+aE_{25}+bE_{34}.$$
Similarly, along $\tilde{C}$ the splitting $\langle e_1,e_3,e_4,e_6\rangle\oplus \langle e_2,e_5\rangle$ is preserved, and so the tangent vector has image
$$v_2=(E_{46}+E_{13})+cE_{25}+dE_{34}.$$
But the tangent plane to the image of a VHS under the period map at any point is always an abelian subalgebra of $\mathfrak{g}$, and $$[v_1,v_2]=c(E_{15}-E_{26})+b(E_{36}-E_{14}).$$  So $b=0=c$, which is the required statement.
\end{proof}

\appendix

\section{Hodge points from involutions}

In this section, we prove the existence of Hodge points at fixed points of operators with an involution coming from Hadamard products of rational elliptic surfaces. 
This strategy appeared in \cite{Elmi_2020} and was later extended in \cite{BonischEtAl_2022}.
It seems to be folklore that such involutions induce the existence of Hodge points, but to the best of our knowledge, no such proof appears explicitly in the literature.

In the case of Hadamard products of elliptic families, algebraic isogeny correspondences may induce an involution of the parameter together with an isomorphism of the associated rational variation of Hodge structure. 
The following proposition explains why its smooth fixed points are Hodge points.

\begin{proposition}\label{prop:hodge_points_involution}
Let $\mathcal V$ be a polarised rational variation of Hodge structure of weight three and Hodge numbers $(1,1,1,1)$ over a smooth complex curve $B$. 
Suppose that:
\begin{enumerate}
    \item There exists a nontrivial holomorphic involution
    $\iota:B\to B$ fixing a point $t_0\in B$.
    \item The involution lifts to an isomorphism of rational variations of Hodge structure
    \begin{equation}
        T:\iota^*\mathcal  V_{\mathbb Q} \longrightarrow \mathcal V_{\mathbb Q},
    \end{equation}
    whose restriction at $t_0$ satisfies $T_{t_0}^2=1$.
    \item Infinitesimal Torelli holds at $t_0$.
\end{enumerate}
Then the Hodge structure at $t_0$ admits a decomposition
\begin{equation}
    \mathcal V_{t_0} = V'\oplus V''
\end{equation}
into two rational sub-Hodge structure of dimension two, where the components have types $(1,0,0,1)$ and $(0,1,1,0)$, respectively.
In particular, $t_0$ is a Hodge point.
\end{proposition}

\begin{proof}
Since $\iota$ is a nontrivial holomorphic involution fixing $t_0$, we have $\iota'(t_0)=-1$.

The map $T_{t_0}$ preserves the Hodge decomposition.
In particular, there is a Hodge decomposition  of $\mathcal V_{t_0}$ into eigenspaces: $\mathcal V_{t_0} = \ker(T_{t_0}-1)\oplus \ker(T_{t_0}+1)$.
Since $F^{3}\mathcal V_{t_0}$ is one-dimensional and $T_{t_0}^2=1$, there exists $\varepsilon\in\{\pm1\}$ such that
\begin{equation}
    T_{t_0}|_{F^3\mathcal V_{t_0}}
        =\varepsilon\,\mathrm{id}.
\end{equation}
As $T_{t_0}$ is defined over $\mathbb Q$, it commutes with complex conjugation, and therefore the $(1,0,0,1)$ piece of $\mathcal V_{t_0}$ is contained in the $\varepsilon$-eigenspace of $T_{t_0}.$

Let \(\Omega\) be a local holomorphic section of \(F^3\mathcal V\). Since \(T\) is compatible with the Gauss–Manin connection and \(\iota'(t_0)=-1\), differentiating the identity defining the action of \(T\) on \(\Omega\) gives, modulo \(F^3\mathcal V_{t_0}\),
\begin{equation}
T_{t_0}(\nabla_{\partial_t}\Omega)
\equiv -\varepsilon\nabla_{\partial_t}\Omega.
\end{equation}
By infinitesimal Torelli, the class of \(\nabla_{\partial_t}\Omega\) in \(F^2/F^3\) is nonzero. 
Hence \(T_{t_0}\) acts by \(-\varepsilon\) on \(H^{2,1}\), and therefore also on \(H^{1,2}\) by complex conjugation.

It follows that the decomposition
\begin{equation}
    \mathcal V_{t_0} = \ker(T_{t_0}-\varepsilon I)\oplus \ker(T_{t_0}+\varepsilon I)
\end{equation}
is a decomposition of Hodge structure of type $(1,0,0,1)\oplus (0,1,1,0)$.
Since $T_{t_0}$ is rational, both eigenspaces are defined over $\mathbb Q$. 
They therefore give the required decomposition into rational sub-Hodge structures.
\end{proof}

We now apply the proposition to Calabi--Yau operators obtained as Hadamard products of elliptic Picard--Fuchs operators. 
Recall that the Hadamard product of two elliptic families can be realised geometrically through a fibre product
\begin{equation}
    X_t=E_s\times_{\mathbb P^1}E'_{t/s},
\end{equation}
whose periods are given by the multiplicative convolution of the periods of the elliptic factors. 
Suppose that the two elliptic families admit algebraic isogeny correspondences covering the transformations
\begin{equation}
    s_1\longmapsto \frac{1}{\alpha s_1},
    \qquad
    s_2\longmapsto \frac{1}{\beta s_2}.
\end{equation}
These induce an algebraic correspondence between the fibre products with parameters
\begin{equation}
    t=s_1s_2
    \qquad\text{and}\qquad
    \iota(t)=\frac{1}{\alpha\beta t}.
\end{equation}
At a fixed point $t_0^2=1/\alpha\beta$, this becomes a self-correspondence of the fibre product. 
Since algebraic correspondences act rationally on cohomology, the induced action preserves the rational Hodge structure. 
If the correspondence restricts to an isomorphism of the relevant weight-three VHS and its square acts as a nonzero rational scalar, it can be normalised to an involution over $\mathbb Q$ whenever that scalar is a square in $\mathbb Q$. 
Provided the fixed point is smooth and infinitesimal Torelli holds, the proposition then shows that $t_0$ is a rank-two attractor point.

For the Hadamard squares, the two elliptic correspondences coincide, so their composition factors naturally produce a square normalisation. 
More generally, mixed Hadamard products can also satisfy the rationality condition when the product of the corresponding isogeny degrees is a rational square, and the gauge scalings of the involution on the elliptic families are the same.
The former condition ensures that the induced involution $T_{t_0}$ acts rationally, and the latter ensures that the involutions of the underlying families induce one for the Hadamard product.
Table~\ref{tab:scaling_involutions} describes the involutions of the elliptic families.
\begin{table}[ht]
\footnotesize
\centering
\begin{tabular}{cccc}
\toprule
Elliptic family & Scaling $\alpha$ & \thead{Squarefree\\ isogeny degree} & Gauge \\
\midrule
$A$  & $256$ & 1 & $t^{1/2}$\\
$a$  & $-8$ & 2 & $t$ \\
$b$  & $-1$ & 1 & $t$ \\
$c$  & $9$ & 3 & $t$ \\
$d$  & $32$ & 2 & $t$ \\
$e$  & $256$ & 1 & $t$ \\
\bottomrule
\end{tabular}
\quad
\begin{tabular}{cccc}
\toprule
Elliptic family & Scaling $\alpha$&  \thead{Squarefree\\ isogeny degree} & Gauge  \\
\midrule
$f$  & $27$ & 1 & $t$  \\
$g$  & $72$  & 6 & $t$ \\
$h$  & $729$ & 3 & $t$ \\
$i$  & $4096$ & 2 & $t$ \\
$j$  & $186624$ & 1 & $t$  \\
\\
\bottomrule
\end{tabular}
\caption{Scaling coefficients and squarefree part of the isogeny degree of the elliptic families with involutions.}
\label{tab:scaling_involutions}
\end{table}

Applying Proposition~\ref{prop:hodge_points_involution} to smooth fixed points of involutions of Hadamard products of pairs of compatible elliptic surfaces listed in Table~\ref{tab:scaling_involutions} yields Theorem~\ref{thm:hodge_points_involutions}.
Several products with Hodge points are missing from Table~\ref{tab:hodge_points_involutions} because they do not have a corresponding AESZ number.
We remark that the overlap between the lists in Tables~\ref{tab:certified_hodge_points} and \ref{tab:hodge_points_involutions} is quite small.

\printbibliography

\end{document}